\documentclass[11pt,reqno]{amsart}
\usepackage{graphicx}
\usepackage{booktabs}
\usepackage{caption}
\usepackage{amssymb}
\usepackage[noadjust]{cite}
\usepackage{amsmath}
\usepackage{amsthm}
\usepackage{url}
\usepackage{enumitem}

\usepackage[linktocpage=true,colorlinks,citecolor=magenta,linkcolor=blue,urlcolor=magenta]{hyperref}

\makeatletter
\@namedef{subjclassname@2020}{%
  \textup{2020} Mathematics Subject Classification}
\makeatother

\numberwithin{equation}{section}
\allowdisplaybreaks[4]
\newtheorem{thm}{Theorem}

\newtheorem{lem}[thm]{Lemma}

\theoremstyle{definition}

\theoremstyle{remark}
\newtheorem{rem}[thm]{Remark}
\newtheorem*{rem*}{Remark}

\def\H{\mathbb H}
\def\SS{\mathbb S}

\begin{document}
\title[Scaling inequalities for Steklov eigenvalues]{Scaling inequalities for fourth-order Steklov eigenvalues in space forms}

\author[H.~Zeng]{Hang~Zeng}
\address{School of Mathematical Sciences, University of Chinese Academy of Sciences, Beijing 100049, P.~R.~China}
\address{Institute of Applied Mathematics, Academy of Mathematics and Systems Science, Chinese Academy of Sciences, Beijing 100190, P.~R.~China}
\email{\href{mailto:zenghang25@mails.ucas.ac.cn}{zenghang25@mails.ucas.ac.cn}}

\author[Y.~Zou]{Yuxun~Zou}
\address{School of Mathematical Sciences, University of Chinese Academy of Sciences, Beijing 100049, P.~R.~China}
\address{Institute of Applied Mathematics, Academy of Mathematics and Systems Science, Chinese Academy of Sciences, Beijing 100190, P.~R.~China}
\email{\href{mailto:zouyuxun25@mails.ucas.ac.cn}{zouyuxun25@mails.ucas.ac.cn}}
\date{\today}


\begin{abstract}
For two fourth-order Steklov problems on geodesic balls in the standard sphere $\mathbb S^n$ and hyperbolic space $\mathbb H^n$ with $n\geq 3$, we prove scaling inequalities analogous to the Euclidean scaling laws. When normalized by natural geometric factors, the distinct eigenvalues either are strictly monotone with respect to the geodesic radius or change monotonicity once; explicit conditions on the dimension $n$ and the eigenvalue index $m$ separate these two cases. Consequently, we obtain sharp two-sided estimates for the eigenvalues.
\end{abstract}

\maketitle

\section{Introduction}
In this paper, we investigate scaling inequalities for two fourth-order Steklov eigenvalue problems on geodesic balls in the standard sphere $\mathbb S^n$ and hyperbolic space $\mathbb H^n$ with $n\geq 3$. More precisely, let $B_R$ denote a geodesic ball of radius $R$ in $\mathbb S^n$ ($0<R<\pi$) or $\mathbb H^n$ ($R>0$). We consider the following two eigenvalue problems:
\begin{equation}\label{problem}
	\begin{cases}
		\Delta ^{2} u =0,&\text{ in }  B_R, \\
		u =0, \ \Delta u =\eta \dfrac{\partial u }{\partial \nu },&\text{ on }  \partial B_R,
	\end{cases}
\end{equation}
and
\begin{equation}\label{problem2}
	\begin{cases}
		\Delta ^{2}u =0,&\text{ in }  B_R, \\
		\dfrac{\partial u }{\partial \nu }=0, \ \dfrac{\partial \left ( \Delta u  \right )}{\partial \nu }+\xi u =0,&\text{ on }  \partial B_R,
	\end{cases}
\end{equation}
where $\nu$ denotes the outward unit normal to $\partial B_R$. The eigenvalues of~\eqref{problem} and~\eqref{problem2} form discrete, unbounded sequences (counting multiplicity):
\[
0<\eta_0<\eta_1\le\eta_2\le\dots\nearrow+\infty
\qquad\text{and}\qquad
0=\xi_0<\xi_1\le\xi_2\le\dots\nearrow+\infty.
\]
Without counting multiplicity, we denote the eigenvalues in strictly increasing order by $\{\eta_{(m)}\}_{m\geq0}$ and $\{\xi_{(m)}\}_{m\geq0}$.

Problems~\eqref{problem} and~\eqref{problem2} were first studied by Kuttler and Sigillito \cite{KS68} in 1968 and by Payne \cite{Pay70} in 1970; see, e.g., \cite{BK22} for an introduction to generalized fourth-order Steklov eigenvalue problems. For eigenvalue estimates and asymptotic results, we refer to \cite{WX09,RS12,RS15,Liu11,Liu16,BLSV23,XYY25,HS20,Xio21,Xio22} for \eqref{problem}, and to \cite{XW13,XW18,HS20,Liu16,XYY25,Xio21,Xio22} for \eqref{problem2}.

To motivate the scaling inequalities considered here, we recall that, for a bounded smooth domain $\Omega\subset\mathbb R^n$, every eigenvalue $\eta(\Omega)$ of \eqref{problem} satisfies the scaling identity
\[
t\eta(t\Omega)=\eta(\Omega),\qquad t>0,
\]
while every eigenvalue $\xi(\Omega)$ of \eqref{problem2} satisfies the scaling identity
\[
t^3\xi(t\Omega)=\xi(\Omega),\qquad t>0.
\]
However, in curved spaces, these scaling identities fail, and it is natural to ask whether suitable geometric normalizations yield monotonicity instead. In view of the scaling properties above, we study the monotonicity of
\[
R\longmapsto \eta_{(m)}(R)\varphi(R)
\qquad\text{and}\qquad
R\longmapsto \xi_{(m)}(R)\varphi^3(R)
\]
for several geometric factors $\varphi$. On $\mathbb S^2$, there are four natural geometric factors: the geodesic radius (or the aperture) $R$, the Euclidean radius of the boundary circle $\sin R$, the stereographic radius $\tan (R/2)$, and the area $4\pi \sin^2 (R/2)$.  To obtain sharp two-sided estimates for $\eta_{(m)}$ on $(0,\pi/2)$, we also consider the additional factor $\tan R$. For $\eta_{(m)}$, we therefore study the monotonicity with respect to $R$ of the following quantities in the spherical case:
\[
\eta_{(m)}R,\qquad \eta_{(m)}\sin R,\qquad \eta_{(m)}\sin\frac R2,\qquad
\eta_{(m)}\tan\frac R2, \qquad \eta_{(m)}\tan R.
\]
In the hyperbolic case, we consider
\[
\eta_{(m)}R,\qquad \eta_{(m)}\sinh R,\qquad \eta_{(m)}\sinh\frac R2,\qquad
\eta_{(m)}\tanh\frac R2, \qquad \eta_{(m)}\tanh R.
\]

For $\xi_{(m)}$, we similarly consider the monotonicity with respect to $R$ of the following quantities in the spherical case:
\[
\xi_{(m)}R^3,\qquad \xi_{(m)}\sin^3 R,\qquad \xi_{(m)}\sin^3\frac R2,\qquad
\xi_{(m)}\tan^3\frac R2.
\]
In the hyperbolic case, we consider
\[
\xi_{(m)}R^3,\qquad \xi_{(m)}\sinh^3 R,\qquad \xi_{(m)}\sinh^3\frac R2,\qquad
\xi_{(m)}\tanh^3\frac R2.
\]

Scaling inequalities of this kind were derived by Langford and Laugesen~\cite{LL23b} for Dirichlet and Neumann eigenvalues on two-dimensional geodesic disks in space forms. For the full Dirichlet and Neumann spectra, they considered normalizations based on the stereographic radius and the Euclidean radius of the boundary circle, and also proved monotonicity of the second Neumann eigenvalue normalized by the area, and of the first two Dirichlet eigenvalues normalized by the geodesic radius. As corollaries, they obtained Cheng-type bounds \cite{Che75} for Dirichlet eigenvalues and Bandle-type bounds \cite{Ban72,Ban80} for Neumann eigenvalues. 

Later, Harman \cite{Har25} investigated the monotonicity of the full Robin spectrum on these disks normalized by the stereographic radius and the Euclidean radius of the boundary circle, with the Robin parameter scaled by the latter. He also extended the monotonicity of the full Dirichlet spectrum normalized by the Euclidean radius of the boundary sphere to dimensions $n\geq 3$.

More recently, Harman~\cite{Har26} established analogous monotonicity results on two-dimensional geodesic disks for the full spectra of the clamped vibrating and buckling plate problems under normalizations based on the same geometric factors as in \cite{Har25}. Specifically, for nonnegative tensile parameters or nonpositive elasticity parameters, the eigenvalue and the parameter are scaled by different powers of the same geometric factor, while for nonnegative elasticity parameters they are scaled by distinct geometric factors.

For Steklov-type problems, Lv, Xiong, and Zou~\cite{LXZ25} studied scaling inequalities for the classical Steklov problem and the fourth-order problems~\eqref{problem} and~\eqref{problem2} on geodesic balls in space forms, establishing a nearly complete description in dimension two together with Escobar-type bounds~\cite{Esc00} on geodesic disks of variable curvature. In dimensions $n\geq 3$, they also obtained the scaling inequalities for classical Steklov eigenvalues in~\cite[Thm.~15 and Rem.~16]{LXZ25}. For the fourth-order problems~\eqref{problem} and~\eqref{problem2}, however, only the strict increase of $\eta_{(m)}(R)\sinh R$ in hyperbolic space was proved in~\cite[Thm.~17]{LXZ25}, and all other cases remained open.

In this paper, we determine the monotonicity of all the normalized quantities listed above for~\eqref{problem} and~\eqref{problem2} in dimensions $n\geq 3$. For $\eta_{(m)}$ ($m\geq 1$), explicit conditions on $n$ and $m$ separate strict monotonicity from a decrease followed by an increase, and the normalizations involving $R$, $\sin(R/2)$, and $\tan(R/2)$ share the same thresholds as their hyperbolic analogues with the inequalities reversed. For $\xi_{(m)}$ ($m\geq 1$), the monotonicity depends only on $n$ and holds uniformly in $m$. We also treat $\eta_{(0)}$ separately and obtain sharp two-sided estimates for $\eta_{(m)}$ and $\xi_{(m)}$.

To simplify the statements of our main results, we introduce the following constants for $n\geq 3$:
\[
\begin{aligned}
\theta_n&=n^2-4n+8,\\
\alpha_n&=\sqrt{4n^2-8n+9}-n+3,\\
\beta_n&=\sqrt{3n^2-6n+4}-n+2,\\
\gamma_n&=\sqrt{2n^2-4n+1}-n+1.
\end{aligned}
\]
\begin{rem}
For each $n\geq3$, $4n^2-8n+9=(2n-2)^2+5$ lies strictly between $(2n-2)^2$ and $(2n-1)^2$. Hence $\alpha_n$ is irrational, so $2m=\alpha_n$ has no positive integer solution.
\end{rem}

We now state our main results.

\subsection{Scaling inequalities in the sphere}
We first state our results in $\mathbb S^n$, beginning with $\eta_{(m)}$ ($m\geq1$).
\begin{thm}\label{thm2}
Fix $n\geq3$. For the eigenvalue $\eta_{(m)}$ $(m \geq 1)$ of the geodesic ball of radius $R$ in the $n$-dimensional sphere, we have the following conclusions.
\begin{enumerate}
\item When $4m\geq\theta_n$ or $(m,n)=(1,3)$, the function $\eta_{(m)}\sin R$ is strictly decreasing on $(0,\pi)$; while for $4m<\theta_n$ and $(m,n)\neq(1,3)$, there exists $R_0(n,m)\in(\pi/2,\pi)$ such that $\eta_{(m)}\sin R$ is strictly decreasing on $(0,R_0(n,m))$ and strictly increasing on $(R_0(n,m),\pi)$.
\item When $2m>\alpha_n$, the function $\eta_{(m)} \sin(R/2)$ is strictly increasing on $(0,\pi)$; while for $2m<\alpha_n$, there exists $R_1(n,m)\in(0,\pi)$ such that $\eta_{(m)}\sin(R/2)$ is strictly decreasing on $(0,R_1(n,m))$ and strictly increasing on $(R_1(n,m),\pi)$.
\item When $2m\geq\beta_n$, the function $\eta_{(m)} R$ is strictly increasing on $(0,\pi)$; while for $2m<\beta_n$, there exists $R_2(n,m)\in(0,\pi)$ such that $\eta_{(m)}R$ is strictly decreasing on $(0,R_2(n,m))$ and strictly increasing on $(R_2(n,m),\pi)$.
\item When $2m\geq\gamma_n$, the function $\eta_{(m)}\tan(R/2)$ is strictly increasing on $(0,\pi)$; while for $2m<\gamma_n$, there exists $R_3(n,m)\in(0,\pi)$ such that $\eta_{(m)}\tan(R/2)$ is strictly decreasing on $(0,R_3(n,m))$ and strictly increasing on $(R_3(n,m),\pi)$.
\item For each $m\geq1$, the function $\eta_{(m)}\tan R$ is strictly increasing on $(0,\pi/2)$.
\end{enumerate}
\end{thm}

\begin{rem}\label{rem2}
As $R\to0^+$, the function $\eta_{(m)}R$ converges to $n+2m$. Therefore, using parts (1) and (5) of Theorem~\ref{thm2}, we obtain the following sharp two-sided estimate for $\eta_{(m)}$ in the sphere:
\[
\frac{n+2m}{\tan R}<\eta_{(m)}<\frac{n+2m}{\sin R},\quad R\in(0,\pi/2).
\]
Moreover, combining part~(1) of Theorem~\ref{thm2} with~\eqref{eq-eta} and Lemma~\ref{lem5} shows that the upper bound $\eta_{(m)}<\frac{n+2m}{\sin R}$ holds on the entire interval $(0,\pi)$.
\end{rem}
For $m=0$, we have the following result.
\begin{thm}\label{thm3}
Fix $n \geq 3$. For the eigenvalue $\eta_{(0)}$ of the geodesic ball of radius $R$ in the $n$-dimensional sphere, the functions $\eta_{(0)}\sin R$, $\eta_{(0)}\sin(R/2)$, $\eta_{(0)} R$, and $\eta_{(0)}\tan(R/2)$ are strictly decreasing on $(0,\pi)$.
\end{thm}

We then state our results for $\xi_{(m)}$.

\begin{thm}\label{xi-sphere}
Fix $n\geq3$. For the eigenvalue $\xi_{(m)}$ $(m \geq 1)$ of the geodesic ball of radius $R$ in the $n$-dimensional sphere, we have the following conclusions.
\begin{enumerate}
\item When $n=3$, the function $\xi_{(m)}\sin^3R$ is strictly increasing on $(0,\pi/2)$ and strictly decreasing on $(\pi/2,\pi)$; while for $n\geq 4$, the function $\xi_{(m)}\sin^3R$ is strictly increasing on $(0,\pi)$.
\item For $n\geq3$, the functions $\xi_{(m)}\sin^3(R/2)$, $\xi_{(m)}R^3$, and $\xi_{(m)}\tan^3(R/2)$ are strictly increasing on $(0,\pi)$.
\end{enumerate}
\end{thm}

\begin{rem}\label{rem-xi}
As $R\to0^+$, the function $\xi_{(m)}R^3$ converges to $m^2(n+2m)$. On $\mathbb S^3$, setting $R=\pi/2$ in~\eqref{id3} gives $\xi_{(m)}(\pi/2)=2\tau_m z_m(\pi/2)$, which evaluates to $4m^2\bigl[\Gamma(\frac{m+3}{2})/\Gamma(\frac{m+2}{2})\bigr]^2$ via \cite[Eqs.~(15.5.3), (15.5.13), and~(15.4.26)]{NIST2010}. Therefore, parts~(1) and~(2) of Theorem~\ref{xi-sphere} yield
\[
\frac{m^2(2m+3)}{8\sin^3(R/2)}<\xi_{(m)}\leq\frac{4m^2}{\sin^3R}\left[\frac{\Gamma\bigl(\frac{m+3}{2}\bigr)}{\Gamma\bigl(\frac{m+2}{2}\bigr)}\right]^2, \quad R\in(0,\pi),
\]
with equality on the right if and only if $R=\pi/2$. For $\mathbb S^n$ $(n\geq4)$, combining part~(1) of Theorem~\ref{xi-sphere} with~\eqref{connection} and Lemma~\ref{lem5} gives the sharp two-sided estimate
\[
\frac{m^2(n+2m)}{\sin^3R}<\xi_{(m)}<\frac{(m+n-2)^2(2m+n-4)}{\sin^3R}, \quad R\in(0,\pi).
\]
\end{rem}

\subsection{Scaling inequalities in hyperbolic space}
We first state our results in $\mathbb H^n$, beginning with $\eta_{(m)}$ ($m\geq1$).
\begin{thm}\label{thm6}
Fix $n\geq3$. For the eigenvalue $\eta_{(m)}$ $(m \geq 1)$ of the geodesic ball of radius $R$ in the $n$-dimensional hyperbolic space, we have the following conclusions.
\begin{enumerate}
\item For each $m\geq 1$, the function $\eta_{(m)}\sinh R$ is strictly increasing on $(0,+\infty)$ (see \cite[Thm.~17]{LXZ25}).
\item When $2m<\alpha_n$, the function $\eta_{(m)} \sinh(R/2)$ is strictly increasing on $(0,+\infty)$; while for $2m>\alpha_n$, there exists $R_4(n,m)>0$ such that $\eta_{(m)}\sinh(R/2)$ is strictly decreasing on $(0,R_4(n,m))$ and strictly increasing on $(R_4(n,m),+\infty)$.
\item When $2m\leq\beta_n$, the function $\eta_{(m)} R$ is strictly increasing on $(0,+\infty)$; while for $2m>\beta_n$, there exists $R_5(n,m)>0$ such that $\eta_{(m)}R$ is strictly decreasing on $(0,R_5(n,m))$ and strictly increasing on $(R_5(n,m),+\infty)$.
\item When $2m\leq\gamma_n$, the function $\eta_{(m)}\tanh(R/2)$ is strictly increasing on $(0,+\infty)$; while for $2m>\gamma_n$, there exists $R_6(n,m)>0$ such that $\eta_{(m)}\tanh(R/2)$ is strictly decreasing on $(0,R_6(n,m))$ and strictly increasing on $(R_6(n,m),+\infty)$.
\item For each $m\geq1$, the function $\eta_{(m)}\tanh R$ is strictly decreasing on $(0,+\infty)$.
\end{enumerate}
\end{thm}
\begin{rem}\label{rem-eta-hyp}
Arguing as in Remark~\ref{rem2}, we have $\lim_{R\to0^+}\eta_{(m)}R=n+2m$, whereas~\eqref{eq-eta} and~\eqref{u-sinh} give $\lim_{R\to+\infty}\eta_{(m)}\tanh R=n-1$. Consequently, parts~(1) and~(5) of Theorem~\ref{thm6} yield the sharp two-sided estimate
\[
\max\left\{\frac{n+2m}{\sinh R},\,\frac{n-1}{\tanh R}\right\}<\eta_{(m)}<\frac{n+2m}{\tanh R},\quad R\in(0,+\infty).
\]
\end{rem}
For $m=0$, we have the following result.
\begin{thm}\label{thm7}
Fix $n \geq 3$. For the eigenvalue $\eta_{(0)}$ of the geodesic ball of radius $R$ in the $n$-dimensional hyperbolic space, the functions $\eta_{(0)}\sinh R$, $\eta_{(0)}\sinh(R/2)$, $\eta_{(0)} R$, and $\eta_{(0)}\tanh(R/2)$ are strictly increasing on $(0,+\infty)$.
\end{thm}

We then state our results for $\xi_{(m)}$.
\begin{thm}\label{xi-hyperbolic}
Fix $n\geq 3$. For the eigenvalue $\xi_{(m)}$ $(m \geq 1)$ of the geodesic ball of radius $R$ in the $n$-dimensional hyperbolic space, the functions $\xi_{(m)}\sinh^3R$, $\xi_{(m)}\sinh^3(R/2)$, $\xi_{(m)}R^3$, and $\xi_{(m)}\tanh^3(R/2)$ are strictly decreasing on $(0,+\infty)$.
\end{thm}

\begin{rem}\label{rem-xi-hyp}
Combining~\eqref{connection}, Remark~\ref{rem-eta-hyp}, and Lemma~\ref{lem3} for the lower bound with Remark~\ref{rem-xi} and Theorem~\ref{xi-hyperbolic} for the upper bound, we obtain the sharp two-sided estimate for $R\in(0,+\infty)$
\[
\max\left\{\frac{m^2(n+2m)}{\sinh^3R\cosh^2R},\,\frac{(n-1)m^2}{\sinh^3R\cosh R}\right\}<\xi_{(m)}<\frac{m^2(n+2m)}{\sinh^3R}.
\]
In particular, for $n=3$, the upper bound improves~\cite[Rem.~20]{LXZ25} in $\mathbb H^3$ by removing the factor $\cosh R>1$.
\end{rem}

To prove our main results, we use the radial integral representations of the eigenvalues in terms of the regular solution $u_m$ and introduce $z_m=hu_m'/u_m$, which satisfies a Riccati equation. By differentiating the normalized eigenvalues and eliminating the integral term, we reduce the monotonicity to the signs of auxiliary functions that are polynomials in $z_m$. For $\eta_{(m)}$, Taylor expansions at $R=0$ give the initial signs of these functions. We compute their derivatives at zeros using the Riccati equation and polynomial division in $z_m$, and apply three positivity and sign-change lemmas in Section~2 to describe their possible sign changes. An explicit hypergeometric formula for $u_m$ then gives the asymptotics of the auxiliary functions as $R\to\pi^-$ in $\mathbb S^n$ and $R\to+\infty$ in $\mathbb H^n$, and these asymptotics determine which case occurs. For $\xi_{(m)}$, the case $n\geq 4$ follows directly from upper bounds on $h'z_m$ and the monotonicity of $z_m$, while the case $n=3$ is proved using expansions as $R\to 0^+$ and the positivity lemma, together with an explicit integral identity in $\mathbb S^3$.

The rest of the paper is organized as follows. In Section~2, we review geodesic polar coordinates, the radial eigenvalue representations and hypergeometric formulas for $u_m$, the Riccati equation for $z_m$, and several criteria for sign analysis. In Sections~3 and~4, we prove the results for $\eta_{(m)}$ in $\mathbb S^n$ and $\mathbb H^n$, respectively. Finally, in Section~5 we prove the results for $\xi_{(m)}$ in both space forms.

\section{Preliminaries}
In this section, we first describe $\mathbb S^n$ and $\mathbb H^n$ in geodesic polar coordinates. Let $\mathbb S^n$ be the unit sphere of constant sectional curvature $1$ with north pole $N$, and let $\mathbb H^n$ be the hyperbolic space of constant sectional curvature $-1$. In geodesic polar coordinates $(r,\omega)$, where $r$ is the geodesic distance from the pole ($r\in[0,\pi)$ on $\mathbb S^n\setminus\{-N\}$ and $r\in[0,+\infty)$ on $\mathbb H^n$) and $\omega\in\mathbb S^{n-1}$ is the angular component, the geodesic ball of radius $R$ ($0<R<\pi$ in $\mathbb S^n$ and $R>0$ in $\mathbb H^n$) is given by
\[
B_R=\left\{(r,\omega):0\leq r<R,\ \omega\in\mathbb S^{n-1}\right\},
\]
equipped with the warped product metric $g=dr^2+h^2(r)g_{\mathbb S^{n-1}}$, where
\[
h(r)=
\begin{cases}
\sin r, & \text{on }\mathbb S^n,\\
\sinh r, & \text{on }\mathbb H^n.
\end{cases}
\]
Throughout the paper, we write $K=1$ in the spherical case and $K=-1$ in the hyperbolic case. Then $h$ satisfies
\[
h''=-Kh,\qquad (h')^2+Kh^2=1,\qquad hh''=(h')^2-1,
\]
together with the expansions as $R\to0^+$:
\begin{equation}\label{h-asy}
h(R)=R-\frac{K}{6}R^3+o(R^3),\qquad
h'(R)=1-\frac{K}{2}R^2+\frac{1}{24}R^4+o(R^4).
\end{equation}
In either case, $h$ satisfies Assumption~(A) in \cite{LXZ25}; that is, $h\in C^\infty([0,R])$, $h(r)>0$ for $r\in(0,R]$, $h'(0)=1$, and $h^{(2k)}(0)=0$ for every integer $k\geq0$.

Next, we present the eigenvalue representations, followed by explicit formulas and endpoint asymptotics for $u_m$.
\begin{lem}[{\cite[Lem.~29 and Rem.~30]{LXZ25}}]\label{lem1}
Let $M^n=[0,R]\times \SS^{n-1}$ be an $n$-dimensional ($n\geq 2$) smooth Riemannian manifold equipped with the warped product metric $g=dr^2+h^2(r)g_{\SS^{n-1}}$, where the warping function $h(r)$ satisfies Assumption~(A). For the fourth-order Steklov eigenvalues $\eta_{(m)}$ and $\xi_{(m)}$, we have
\begin{align}
\eta_{(m)}&=\frac{h^{n-1}(R)u_m^2(R)}{\int_0^R h^{n-1}u_m^2\,dr},\quad m\geq 1,\label{eq-eta}\\[4pt]
\xi_{(m)}&=\frac{h^{n-1}(R)(u_m'(R))^2}{\int_0^Rh^{n-1}u_m^2\,dr},\quad m\geq1,\label{eq-xi}
\end{align}
where $u_m$ is a nontrivial regular solution of
\begin{equation}\label{eq-ode}
\left\{
\begin{aligned}
&u_m'' + \frac{(n-1)h'}{h}\,u_m' - \frac{\tau_m}{h^2}u_m = 0, \\[4pt]
&u_m(0)=0,
\end{aligned}
\right.
\end{equation}
and
\begin{equation}\label{eq-eta0}
\eta_{(0)}=\frac{h^{n-1}(R)}{\int_0^R h^{n-1}\,dr}.
\end{equation}
Here $\tau_m=m(m+n-2)$.
\end{lem}
\begin{rem}
For each $m\geq 1$, we choose the sign of the regular solution $u_m$ so that it is positive near the origin. Writing~\eqref{eq-ode} in divergence form $\bigl(h^{n-1}u_m'\bigr)'=\tau_m h^{n-3}u_m$ and noting that $u_m(r)\sim cr^m$ gives $h^{n-1}(r)u_m'(r)\to 0$ as $r\to 0^+$, we integrate from $0$ to $r$ to obtain
\[
h^{n-1}(r)u_m'(r)=\tau_m\int_0^r h^{n-3}(s)u_m(s)\,ds.
\]
This identity shows that $u_m$ cannot have a first positive zero. Hence $u_m>0$ and $u_m'>0$ on $(0,R]$.
\end{rem}

The following lemma gives the explicit expression for $u_m$.
\begin{lem}\label{lem-solution}
For each $m\geq1$, a nontrivial solution of~\eqref{eq-ode} is given by
\begin{equation}\label{eq:um}
u_m(r)=
\begin{cases}
\displaystyle
\left(\tan\frac r2\right)^m
{}_2F_1\!\left(
m,1-\frac n2;m+\frac n2;-\tan^2\frac r2
\right),
& h(r)=\sin r,\\[6pt]
\displaystyle
\left(\tanh\frac r2\right)^m
{}_2F_1\!\left(
m,1-\frac n2;m+\frac n2;\tanh^2\frac r2
\right),
& h(r)=\sinh r,
\end{cases}
\end{equation}
where $r\in(0,\pi)$ in the spherical case and $r\in(0,+\infty)$ in the hyperbolic case.
\end{lem}

\begin{proof}[Proof of Lemma~\ref{lem-solution}]
For $h(r)=\sin r$, introduce the change of variable $x=\tan^2(r/2)$ and set $v_m(x)=u_m(r)$. Then $v_m$ satisfies
\[
x(1+x)v_m''+\frac{n+(4-n)x}{2}v_m'-\frac{\tau_m(1+x)}{4x}v_m=0.
\]
Setting $v_m(x)=x^{m/2}w_m(x)$, we obtain
\[
x(1+x)w_m''+\frac{2m+n+(2m-n+4)x}{2}w_m'+\frac{m(2-n)}{2}w_m=0.
\]
Finally, let $t=-x$ and define $W_m(t)=w_m(x)$. Then
\[
t(1-t)W_m''+\left(m+\frac{n}{2}-\left(m+2-\frac{n}{2}\right)t\right)W_m'-m\left(1-\frac{n}{2}\right)W_m=0.
\]
Choosing the regular solution normalized by $W_m(0)=1$ of this hypergeometric differential equation gives $W_m(t)={}_2F_1(m,1-\frac{n}{2};m+\frac{n}{2};t)$, which yields the spherical formula in~\eqref{eq:um}. The hyperbolic case $h(r)=\sinh r$ follows similarly via $x=\tanh^2(r/2)$.
\end{proof}
\begin{rem}\label{rem-pfaff}
For $\lvert z\rvert<1$ and $c\notin\{0,-1,-2,\ldots\}$, the Gauss hypergeometric function ${}_2F_1(a,b;c;z)$ is defined by
\[
{}_2F_1(a,b;c;z)=\sum_{s=0}^{\infty}\frac{(a)_s(b)_s}{(c)_s\,s!}\,z^s,
\]
where $(q)_0=1$ and $(q)_s=q(q+1)\cdots(q+s-1)$ for $s\geq 1$, and outside the unit disk by analytic continuation; see \cite[Ch.~15]{NIST2010}.
\end{rem}

\begin{rem}
Assume $n\geq 3$. In the spherical case $h(r)=\sin r$, set $\rho=\pi-r$.
Applying \cite[Eq.~(15.8.2)]{NIST2010} for odd $n$ and its terminating
form \cite[Eq.~(15.8.6)]{NIST2010} for even $n$ to the spherical formula
in~\eqref{eq:um}, we obtain the following expansions as $\rho\to0^+$.

\begin{subequations}\label{u-sin}
For $(m,n)\notin\{(1,3),(1,4)\}$, we have
\begin{equation}\label{u-sin-general}
u_m(r)
= A_{m,n}\rho^{-(m+n-2)}
  \left(
    1+B_{m,n}\rho^2+D_{m,n}\rho^4
    +O\!\left(\rho^{\min\{6,\,2m+n-2\}}\right)
  \right),
\end{equation}
where
\begin{align*}
A_{m,n}
&= 2^{m+n-2}
   \frac{\Gamma\!\left(m+\frac n2\right)
         \Gamma\!\left(m+\frac n2-1\right)}
        {\Gamma(m)\Gamma(m+n-1)},\\
B_{m,n}
&= \frac{(m+n-2)(n-m-1)}{6(2m+n-4)},\\
D_{m,n}
&= \frac{(m+n-2)(5m+5n-17)}{1440}
 + \frac{(m+n-2)(4-m-n)(n-2)}{48(2m+n-4)}\\
&\quad
 + \frac{(m+n-2)(m+n-3)(n-2)(n-4)}
        {32(2m+n-4)(2m+n-6)}.
\end{align*}
In the two exceptional cases, we have
\begin{equation}\label{u-sin-special}
u_m(r)=
\begin{cases}
\displaystyle
\frac{3\pi}{4\rho^2}
\left(
  1+\frac{\rho^2}{3}-\frac{2\rho^3}{3\pi}
  +\frac{\rho^4}{15}+O(\rho^5)
\right),
& (m,n)=(1,3),\\[6pt]
\displaystyle
\frac{8}{3\rho^3}
\left(
  1+\frac{\rho^2}{2}-\frac{11\rho^4}{240}+O(\rho^6)
\right),
& (m,n)=(1,4).
\end{cases}
\end{equation}
\end{subequations}

In the hyperbolic case $h(r)=\sinh r$, Gauss's summation formula
\cite[Eq.~(15.4.20)]{NIST2010} applied to~\eqref{eq:um} gives
\[
\lim_{r\to+\infty}u_m(r)
= C_{m,n}
:= \frac{\Gamma\!\left(m+\frac n2\right)\Gamma(n-1)}
        {\Gamma\!\left(\frac n2\right)\Gamma(m+n-1)}.
\]
Using the divergence form of~\eqref{eq-ode}, we then obtain, as $r\to+\infty$,
\begin{equation}\label{u-sinh}
u_m(r)=
\begin{cases}
\displaystyle
C_{m,n}-\frac{2m(m+n-2)}{n-3}\,C_{m,n}e^{-2r}
+o(e^{-2r}),
& n\geq 4,\\[6pt]
C_{m,3}-2m(m+1)C_{m,3}\,r e^{-2r}
+O(e^{-2r}),
& n=3.
\end{cases}
\end{equation}
\end{rem}

To analyze the derivatives of the normalized eigenvalues in both space forms, for $m\geq1$ we introduce the weighted logarithmic derivative
\begin{equation}\label{eq3.3}
z_m=\frac{hu_m'}{u_m}.
\end{equation}
Combining~\eqref{eq-eta},~\eqref{eq-xi}, and~\eqref{eq3.3}, we obtain
\begin{equation}\label{connection}
\xi_{(m)}=\frac{z_m^2\eta_{(m)}}{h^2}.
\end{equation}
By~\eqref{eq-ode}, $z_m$ satisfies the Riccati equation
\begin{equation}\label{z}
z_m'=-\frac{z_m^2+(n-2)h'z_m-\tau_m}{h}.
\end{equation}
Direct computation using~\eqref{h-asy} and~\eqref{z} gives $z_m(0)=m$, $z_m'(0)=z_m'''(0)=0$, $z_m''(0)=K\frac{(n-2)m}{2m+n}$, and
\[
z_m''''(0)=-\frac{m(n-2)(4m^2-5n^2-2mn+4m+8n)}{(2m+n)^2(2m+n+2)},
\]
and hence, as $R\to0^+$,
\begin{equation}\label{eq-z-asy}
\begin{aligned}
z_m(R)&=m+K\frac{(n-2)m}{2(2m+n)}R^2\\
&\quad-\frac{m(n-2)(4m^2-5n^2-2mn+4m+8n)}{24(2m+n)^2(2m+n+2)}R^4+o(R^4).
\end{aligned}
\end{equation}
Moreover, for any smooth functions $a_2,a_1,a_0$ of $R$ with $a_2\neq0$, set $F(R)=a_2z_m^2+a_1z_m+a_0$. Differentiating $F$ via~\eqref{z} and applying polynomial division in $z_m$ yields $hF'=CF+D$, where $C=-2z_m+\frac{ha_2'-2(n-2)h'a_2+a_1}{a_2}$ and $D=d_1z_m+d_0$. Thus $F(R)=0$ implies
\begin{equation}\label{deg2}
F'\big|_{F=0}=\frac{d_1z_m+d_0}{h},
\end{equation}
where
\begin{align*}
d_1&=(n-2)h'\,a_1+h\left(a_1'-\frac{a_1}{a_2}a_2'\right)+2\tau_m a_2+2a_0-\frac{a_1^2}{a_2},\\[3pt]
d_0&=2(n-2)h'\,a_0+h\left(a_0'-\frac{a_0}{a_2}a_2'\right)+\tau_m a_1-\frac{a_0a_1}{a_2}.
\end{align*}

Finally, we list three lemmas for positivity and sign changes of smooth functions.
\begin{lem}\label{lem2}
Fix $A\in(0,+\infty]$. Let $F(R)$ be a smooth function on $(0,A)$ admitting a convergent power-series expansion $F(R)=\sum_{i=0}^{+\infty} a_iR^i$ for $0<R<R_0$ with some $R_0>0$. Let $k$ be the smallest index such that $a_k \neq 0$. Assume that
\begin{enumerate}
\item $a_k>0$;
\item for every $R\in(0,A)$, $F(R)=0$ implies $F'(R)>0$.
\end{enumerate}
Then $F(R) > 0$ on $(0,A)$.
\end{lem}
\begin{proof}[Proof of Lemma~\ref{lem2}]
By~(1), there exists $\epsilon>0$ such that $F(R)>0$ on $(0,\epsilon)$. Assume that $F=0$ has a solution. Take
\[
R_*=\inf\{R\in(0,A):F(R)=0\}\geq\epsilon.
\]
Then we have $F(R_*)=0$ and $F'(R_*)\leq0$, contradicting~(2). Thus $F>0$ on $(0,A)$.
\end{proof}

\begin{lem}\label{lem2-change}
Fix $A\in(0,+\infty]$. Let $F(R)$ be a smooth function on $(0,A)$ admitting a convergent power-series expansion $F(R)=\sum_{i=0}^{+\infty} a_iR^i$ for $0<R<R_0$ with some $R_0>0$, and let $k$ be the smallest index such that $a_k\neq0$. Assume that $a_k<0$ and that there exists $R_*\in(0,A)$ such that:
\begin{enumerate}
\item For every $R\in(0,R_*)$, $F(R)=0$ implies $F'(R)<0$;
\item if $F(R_*)=0$, then either $F'(R_*)<0$, or $F'(R_*)=0$ and $F''(R_*)>0$;
\item for every $R\in(R_*,A)$, $F(R)=0$ implies $F'(R)>0$.
\end{enumerate}
Then either $F(R)<0$ on $(0,A)$, or there exists a unique $R_0\in(R_*,A)$ such that $F(R)<0$ on $(0,R_0)$ and $F(R)>0$ on $(R_0,A)$. In particular, if $\liminf_{R\to A^-}F(R)>0$ (possibly $+\infty$), then the latter case holds.
\end{lem}
\begin{proof}[Proof of Lemma~\ref{lem2-change}]
Applying Lemma~\ref{lem2} to $-F$ on $(0,R_*)$, we have $F<0$ on $(0,R_*)$. If $F(R_*)=0$, then $F'(R_*)\geq0$. From~(2) we have $F'(R_*)=0$ and $F''(R_*)>0$, forcing $F(R)>0$ for $R<R_*$ sufficiently close to $R_*$, a contradiction. Thus $F(R_*)<0$. If $F$ has no zeros in $(R_*,A)$, then $F<0$ on $(0,A)$. Otherwise, let $R_0=\inf\{R\in(R_*,A):F(R)=0\}>R_*$. Then $F<0$ on $(0,R_0)$, $F(R_0)=0$, and $F'(R_0)>0$ by~(3), so $F>0$ just to the right of $R_0$. If $F$ vanished again on $(R_0,A)$, its first zero $R_1>R_0$ would satisfy $F'(R_1)\leq0$, contradicting~(3). Hence $F>0$ on $(R_0,A)$, and the final assertion is immediate.
\end{proof}

\begin{rem}\label{rem-change}
For $F(R)=a_2z_m^2+a_1z_m+a_0$, recall from~\eqref{deg2} that $hF'=CF+d_1z_m+d_0$. Then we have
\[
F'=\frac{C}{h}F+\frac{d_1z_m+d_0}{h}.
\]
Moreover, when $a_2a_0<0$, let $z_-<0<z_+$ be the roots of $a_2z^2+a_1z+a_0=0$. Since $F=a_2(z_m-z_-)(z_m-z_+)$ with $z_m-z_->0$, substituting $z_m=z_++\frac{F}{a_2(z_m-z_-)}$ into the identity above yields
\[
F'=\left(\frac{C}{h}+\frac{d_1}{ha_2(z_m-z_-)}\right)F+\frac{d_1z_++d_0}{h}.
\]
Hence, whenever $\frac{d_1z_m+d_0}{h}=WM$ or $\frac{d_1z_++d_0}{h}=WM$ on $(0,A)$ for some smooth functions $W,M$ with $W>0$, we have $F'=\widetilde{C}F+WM$ for a smooth function $\widetilde{C}$. Differentiating this at any zero $R_*\in(0,A)$ of $M$ shows that if $F(R_*)=0$, then $F'(R_*)=0$ and $F''(R_*)=W(R_*)M'(R_*)$; in particular, if $M'(R_*)>0$, then condition~(2) of Lemma~\ref{lem2-change} holds automatically.
\end{rem}

\begin{lem}\label{lem2'}
Fix $A\in(a,+\infty]$. Let $F(R)$ be a smooth function on $[a,A)$ satisfying $F(a)>0$. Assume that for any two zeros $R_1<R_2$ of $F$ in $(a,A)$, one has $F'(R_1)>F'(R_2)$. Then $F$ changes sign at most once on $(a,A)$.
\end{lem}

\begin{proof}[Proof of Lemma~\ref{lem2'}]
Suppose that $F$ changes sign at least twice on $(a,A)$. Since $F(a)>0$, there is a connected component $(R_1,R_2)$ of $\{R\in(a,A):F(R)<0\}$ whose endpoints lie in $(a,A)$. By continuity, $F(R_1)=F(R_2)=0$ and $F'(R_1)\leq0\leq F'(R_2)$, contradicting $F'(R_1)>F'(R_2)$.
\end{proof}

\section{Proofs of the results for \texorpdfstring{$\eta_{(m)}$}{eta\_(m)} in the \texorpdfstring{$n$}{n}-dimensional sphere}
Throughout this section, we work on the sphere $\SS^n$, so $K=1$, $h(r)=\sin r$, $h'(r)=\cos r$, and $(h')^2+h^2=1$. The following four lemmas provide the necessary estimates for the proof of Theorem~\ref{thm2}.
\begin{lem}\label{lem5}
We have
\begin{equation}\label{z-lim}
\lim_{R\to\pi^-} z_m=m+n-2,
\end{equation}
and
\[
\lim_{R\to\pi^-}\frac{h^nu_m^2}{\int_0^Rh^{n-1}u_m^2\,dr}=2m+n-4.
\]
\end{lem}
\begin{proof}[Proof of Lemma~\ref{lem5}]
Combining~\eqref{eq3.3} with~\eqref{u-sin} gives~\eqref{z-lim}. Applying L'H\^opital's rule, we obtain
\begin{align*}
\lim_{R\to\pi^-}\frac{h^nu_m^2}{\int_0^Rh^{n-1}u_m^2\,dr}
&=\lim_{R\to\pi^-}\frac{nh^{n-1}h'u_m^2+2h^nu_mu_m'}{h^{n-1}u_m^2}\\
&=\lim_{R\to\pi^-}(nh'+2z_m)=2m+n-4.
\end{align*}
Thus we complete the proof.
\end{proof}

\begin{lem}\label{lem4}
We have $h'z_m<m$ for $R\in(0,\pi)$. Moreover, if $2m > n-4$, then
\[
(1+h')z_m < 2m,\quad R\in(0,\pi).
\]
\end{lem}
\begin{proof}[Proof of Lemma~\ref{lem4}]
First, on $(0,\pi/2)$ we set $F=h'z_m-m$. Using~\eqref{h-asy} and~\eqref{eq-z-asy}, we get
\[
F=-\frac{m^2+m}{2m+n}R^2+o(R^2),\quad \text{as } R\to 0^+.
\]
In addition, $F=0$ implies
\begin{align*}
F'\big|_{F=0}&=-hz_m+h'z_m'
=\frac{1}{h}\left(-h'z_m^2-\left((n-2)(h')^2+h^2\right)z_m+\tau_mh'\right)\\
&=\frac{1}{hh'}\left(\tau_m(h')^2-mh^2-m(n-2)(h')^2-m^2\right)=-\frac{m(m+1)h}{h'}<0.
\end{align*}
Applying Lemma~\ref{lem2} to $-F$, we obtain $F<0$ on $(0,\pi/2)$. Since $h'\leq0$ on $[\pi/2,\pi)$, we have $h'z_m\leq 0<m$ there. Then $h'z_m<m$ holds on $(0,\pi)$.

Next consider $G=(1+h')z_m-2m$. By~\eqref{h-asy} and~\eqref{eq-z-asy}, we have
\[
G=\frac{m(n-4-2m)}{2(2m+n)}R^2+o(R^2),\quad \text{as } R\to 0^+.
\]
In addition, $G=0$ implies
\begin{align*}
G'\big|_{G=0}&=\frac{1}{h}\left(-h^2z_m+(h'+1)\left(\tau_m-z_m^2-(n-2)h'z_m\right)\right)\\
&=\frac{1}{h(h'+1)}\left(m(m-n+4)(h')^2+2m^2h'-3m^2+mn-4m\right).
\end{align*}
Set $H=m(m-n+4)(h')^2+2m^2h'-3m^2+mn-4m$. If $m\geq n-4$, then clearly $H<H\big|_{h'=1}=0$ on $(0,\pi)$. If $m<n-4$, note that
\[
-\frac{2m^2}{2m(m-n+4)}-1=-\frac{2m-n+4}{m-n+4} \geq 0.
\]
Thus we also have $H<H\big|_{h'=1}=0$ on $(0,\pi)$. Applying Lemma~\ref{lem2} to $-G$, we complete the proof.
\end{proof}
\begin{rem}\label{rem16}
Let $\{\sigma_{(m)}\}_{m\geq1}$ be the positive classical Steklov eigenvalues without counting multiplicity. Then $z_m=h\sigma_{(m)}$. Combining Lemma~\ref{lem4} with~\cite[Thm.~15]{LXZ25}, we obtain the following two-sided estimate for $\sigma_{(m)}$ on the sphere:
\[
\frac{m}{\sin R}<\sigma_{(m)}<\frac{2m}{\sin(2R)},\quad R\in(0,\pi/2).
\]
\end{rem}

\begin{lem}\label{nh'+2z_m}
We have $nh'+2z_m>0$ on $(0,\pi)$.
\end{lem}

\begin{proof}[Proof of Lemma~\ref{nh'+2z_m}]
Consider $F=nh'+2z_m$. Then $F(0)=2m+n>0$, and
\begin{align*}
hF'\big|_{F=0}&=-nh^2+2\tau_m-2z_m^2-2(n-2)h'z_m\\
&=\left(\frac{1}{2}n^2-n\right)(h')^2+2\tau_m-n\geq 2(n-1)-n>0.
\end{align*}
Applying Lemma~\ref{lem2} to $F$, we obtain $F>0$ on $(0,\pi)$.
\end{proof}

\begin{lem}\label{lemf}
Set $f=h^{n-1}u_m^2$. We have $f'>0$ and $2(f')^2-ff''>0$ on $(0,\pi)$.
\end{lem}

\begin{proof}[Proof of Lemma~\ref{lemf}]
Set $a=n-1$ and $p=h'$. Direct computation gives $f'=(n-1)h^{n-2}pu_m^2+2h^{n-1}u_mu_m'=h^{n-2}u_m^2(ap+2z_m)$. Setting $F=ap+2z_m$, we have $F(0)=2m+a>0$ and
\[
hF'\big|_{F=0}=-(n-1)h^2+2\tau_m-2z_m^2-2(n-2)pz_m
=\frac{1}{2}(n-1)^2p^2+2\tau_m-a>0.
\]
Applying Lemma~\ref{lem2} to $F$, we obtain $F>0$, leading to $f'>0$. Next consider
\[
D=\frac{h^2}{f^2}\left(2(f')^2-ff''\right)=6z_m^2+6apz_m+a^2p^2+a-2\tau_m.
\]
Notice $D(0)=(2m+a)(2m+a+1)>0$. From~\eqref{deg2}, we have
\[
hD'\big|_{D=0}=2Bz_m+pC=\frac{B^{3/2}}{\sqrt{3}}+p(C-aB),
\]
where $B=a^2p^2+4\tau_m-2a>0$, $C=a^3p^2+4(a+1)\tau_m-a(a+2)$, and the second equality holds because $D=0$ gives $z_m=\frac{-3ap\pm\sqrt{3B}}{6}$, where only $z_m=\frac{-3ap+\sqrt{3B}}{6}$ is admissible since $2z_m+ap=F>0$. In what follows, whenever we solve a quadratic equation for $z_m$, the leading coefficient is negative and the constant term is positive, so the two roots have opposite signs. Since $z_m>0$, we always take the positive root. On $(0,\pi/2]$, clearly $hD'\big|_{D=0}>0$. For $R\in(\pi/2,\pi)$, set $x=-p\in(0,1)$ and hold $a$ and $x$ fixed. We need to show that
\[
\phi(\tau)=\frac{(a^2x^2+4\tau-2a)^{3/2}}{\sqrt{3}}-x\bigl(4\tau+a(a-2)\bigr)>0
\]
for $\tau\geq n-1=a$. Notice $\phi'(\tau)=2\sqrt{3}(a^2x^2+4\tau-2a)^{1/2}-4x>0$. Then the arithmetic-geometric mean inequality $a^2x^2+2a\geq3\sqrt[3]{a^4x^2}$ gives
\[
\phi(\tau)\geq\phi(a)=\frac{(a^2x^2+2a)^{3/2}}{\sqrt{3}}-xa(a+2)\geq 3a^2x-ax(a+2)>0.
\]
Since $D(0)>0$ and $D'\big|_{D=0}>0$, Lemma~\ref{lem2} yields $D>0$ on $(0,\pi)$.
\end{proof}

We are now ready to prove Theorem~\ref{thm2} and Theorem~\ref{thm3}. First we give the proof of Theorem~\ref{thm2}.
\begin{proof}[Proof of Theorem~\ref{thm2}]
(1) Consider $F=\log\bigl(\eta_{(m)}\sin R\bigr)=n\log h+2\log u_m-\log\bigl(\int_0^Rh^{n-1}u_m^2\,dr\bigr)$. Then
\begin{align*}
F'&=\frac{nh'}{h}+\frac{2u_m'}{u_m}-\frac{h^{n-1}u_m^2}{\int_0^Rh^{n-1}u_m^2\,dr}\\
&=\frac{1}{h\int_0^Rh^{n-1}u_m^2\,dr}\left((nh'+2z_m)\int_0^Rh^{n-1}u_m^2\,dr-h^nu_m^2\right).
\end{align*}
Set
\[
G=\int_0^R h^{n-1}u_m^2\,dr-\frac{h^nu_m^2}{nh'+2z_m}.
\]
By Lemma~\ref{nh'+2z_m}, $G$ has the same sign as $F'$. Notice $G(0)=0$, and
\[
G'=\frac{h^{n-1}u_m^2}{(nh'+2z_m)^2}H,
\qquad
H=-2z_m^2-2(n-2)h'z_m-nh^2+2\tau_m.
\]
Using~\eqref{h-asy} and~\eqref{eq-z-asy}, we have
\[
H=-\frac{n^2+4m}{2m+n}R^2+o(R^2),\quad \text{as } R\to 0^+.
\]
Moreover, choosing $a_2=-2$, $a_1=-2(n-2)h'$, and $a_0=-nh^2+2\tau_m$ in~\eqref{deg2}, we have $H'\big|_{H=0}=-h(n^2h'+4z_m)$. Set $I=4z_m+n^2h'$. Obviously $I>0$ on $(0,\pi/2]$. In addition, we have
\[
hI'\big|_{I=0}=4\tau_m-n^2-n^2\left(\frac{1}{2}n-1\right)^2(h')^2.
\]
Note that $(hI)'\big|_{hI=0}=hI'\big|_{I=0}$ is strictly decreasing on $(\pi/2,\pi)$ and $(hI)(\pi/2)>0$. Applying Lemma~\ref{lem2'} to $hI$ on $[\pi/2,\pi)$, we obtain that $I$ changes sign at most once on $(0,\pi)$. Moreover, at the first zero $R_*\in(\pi/2,\pi)$ of $I$, one has $I'(R_*)<0$. If not, we have $I(R_*)=I'(R_*)=0$, leading to $h(R_*)I''(R_*)=2n^2(\frac{n}{2}-1)^2h'(R_*)h(R_*)<0$, a contradiction. Next, note that $H'\big|_{H=0}=-hI$ has the opposite sign to $I$. Applying Lemma~\ref{lem2} to $-H$ when $I>0$ on $(0,\pi)$, or Lemma~\ref{lem2-change} to $H$ (taking $W=h$ and $M=-I$ in Remark~\ref{rem-change} here) otherwise, we conclude that either $H<0$ throughout $(0,\pi)$, or $H$ changes sign at a unique point in $(\pi/2,\pi)$ from negative to positive.

Next, let $\rho=\pi-R$. For $(m,n)\notin\{(1,3),(1,4)\}$,~\eqref{u-sin} gives
\[
H=\frac{c_2}{2m+n-4}\rho^2+\frac{c_4}{3(2m+n-6)(2m+n-4)^2}\rho^4+O(\rho^5)
\]
as $\rho\to0^+$, where $c_2=n^2-4n+8-4m$ and
\[
\begin{aligned}
c_4&=16m^3+(-10n^2+44n-112)m^2+(-10n^3+70n^2-188n+256)m\\
&\quad-n^4+20n^3-96n^2+200n-192.
\end{aligned}
\]
For the two exceptional cases, the corresponding expansions are
\[
H=
\begin{cases}
\displaystyle
\rho^2-\frac{12}{\pi}\rho^3-\frac{1}{3}\rho^4+O(\rho^5), & (m,n)=(1,3),\\[6pt]
\displaystyle
2\rho^2-\frac{20}{3}\rho^4+O(\rho^5), & (m,n)=(1,4).
\end{cases}
\]

(1.1) For $4m>n^2-4n+8$, we have $c_2<0$. Then $H<0$ and hence $G<0$, leading to $F'<0$. It follows that $\eta_{(m)}\sin R$ is strictly decreasing on $(0,\pi)$.

(1.2) For $4m=n^2-4n+8$ (which implies $2m+n-6>0$), we have $c_4\big|_{c_2=0}=-\frac{3}{8}n^3(n-2)^3<0$. The rest of the proof follows as in case~(1.1).

(1.3) For $4m<n^2-4n+8$, we first compute the limit of $G$ as $R\to\pi^-$. By~\eqref{u-sin} for $(m,n)\neq(1,3)$, and using $u_1(r)=\frac{3(r-\sin r\cos r)}{4\sin^2 r}$ from~\eqref{eq:um} for $(m,n)=(1,3)$, we obtain
\[
G(\pi^-)=
\begin{cases}
+\infty, & 4m<n^2-4n+8,\quad (m,n)\neq(1,3),\\[6pt]
-\dfrac{27\pi}{32}, & (m,n)=(1,3).
\end{cases}
\]
Notice $c_2>0$, so $H>0$ near $\pi$. Applying Lemma~\ref{lem2-change} to $H$ at $R_*$, we obtain that there exists $R^\star\in(\pi/2,\pi)$ such that $H<0$ on $(0,R^\star)$ and $H>0$ on $(R^\star,\pi)$. For $(m,n)\neq(1,3)$, we have $G(\pi^-)=+\infty$. Then there exists $R_0(n,m)\in(\pi/2,\pi)$ such that $G<0$ on $(0,R_0(n,m))$ and $G>0$ on $(R_0(n,m),\pi)$, and the conclusion follows since $F'$ has the same sign as $G$. For $(m,n)=(1,3)$, notice $G(\pi^-)<0$, so $G<0$ and hence $F'<0$ on $(0,\pi)$. This completes the proof of part~(1).

(2) Consider $F=\log\bigl(\eta_{(m)}\sin(R/2)\bigr)$. Then
\[
F'=\frac{1}{2h\int_0^Rh^{n-1}u_m^2\,dr}\left(((2n-1)h'+4z_m+1)\int_0^Rh^{n-1}u_m^2\,dr-2h^nu_m^2\right).
\]
Set
\[
G=\int_0^Rh^{n-1}u_m^2\,dr-\frac{2h^nu_m^2}{(2n-1)h'+4z_m+1}.
\]
Since $(2n-1)h'+4z_m+1\geq 2(nh'+2z_m)>0$ by Lemma~\ref{nh'+2z_m}, $G$ has the same sign as $F'$. Note that $G(0)=0$. In addition, we have
\[
G'=\frac{h^{n-1}u_m^2}{\left((2n-1)h'+4z_m+1\right)^2}H,
\]
where
\[
H=-8z_m^2+\left((12-8n)h'+4\right)z_m+8\tau_m-(2n-1)h^2+2(n-1)(h'-1).
\]
Using~\eqref{h-asy} and~\eqref{eq-z-asy}, we get
\[
H=\frac{4m^2-3n^2+4mn-12m+2n}{2m+n}R^2+o(R^2),\quad \text{as } R\to 0^+.
\]

(2.1) For $2m>\sqrt{4n^2-8n+9}-n+3$, we have $4m^2-3n^2+4mn-12m+2n>0$. Choosing $a_2=-8$, $a_1=(12-8n)h'+4$, and $a_0=8\tau_m-(2n-1)h^2+2(n-1)(h'-1)$ in~\eqref{deg2}, we get
\begin{align*}
H'\big|_{H=0}
&=\frac{1-h'}{2h}\Bigl(-(2n-1)^2(h')^2-(8n^2-12n+6)h'\\
&\qquad\qquad{}+16\tau_m+7-8n-8(h'+1)z_m\Bigr)\\
&\geq\frac{1-h'}{2h}\Bigl(-(2n-1)^2-(8n^2-12n+6)+16\tau_m+7-8n-16m\Bigr)\\
&=\frac{2(1-h')}{h}\bigl(4m^2-3n^2+4mn-12m+2n\bigr)>0,
\end{align*}
where the first inequality is due to Lemma~\ref{lem4}. By Lemma~\ref{lem2} we have $H>0$ on $(0,\pi)$. Then $G>0$, leading to $F'>0$. Thus $\eta_{(m)}\sin(R/2)$ is strictly increasing on $(0,\pi)$.

(2.2) For $2m<\sqrt{4n^2-8n+9}-n+3$, $H=0$ implies $H'=\frac{1-h'}{2h}I$, where
\begin{align*}
I&=-(4n^2-8n+7)(h')^2-(8n^2-16n+14)h'+16\tau_m-8n+5 \\
&\quad -2(1+h')\sqrt{(4n^2-8n+7)(h')^2+2h'+16\tau_m-8n+7}.
\end{align*}
Clearly $I$ is strictly increasing on $(0,\pi/2]$ (with $I'>0$ on $(0,\pi/2)$), $I(0)=4(4m^2-3n^2+4mn-12m+2n)<0$, and $I(\pi/2)=16\tau_m-8n+5-2\sqrt{16\tau_m-8n+7}>0$. In addition, on $(\pi/2,\pi)$, we have
\[
I>16\tau_m-8n+5-2\sqrt{16\tau_m+4n^2-16n+16}:=J.
\]
For $m=1$, $J=4n-11>0$. For $m\geq 2$, using $\sqrt{a^2+b^2}\leq |a|+|b|$, we have
\[
J\geq 16\tau_m-8n+5-8\sqrt{\tau_m}-2(2n-4)\geq 8\tau_m-12n+13\geq 4n+13>0.
\]
Then there exists a unique $R_1\in(0,\pi/2)$ such that $I<0$ on $(0,R_1)$, $I'(R_1)>0$, and $I>0$ on $(R_1,\pi)$. Notice $H(\pi^-)=4(2m+n-3)>0$. Applying Lemma~\ref{lem2-change} and Remark~\ref{rem-change} to $H$, we obtain that there exists $R_1^*\in(R_1,\pi)$ such that $H<0$ on $(0,R_1^*)$ and $H>0$ on $(R_1^*,\pi)$. Since
\begin{align*}
&\lim_{R\to\pi^-}\Bigl((2n-1)h' + 4z_m + 1-\frac{2h^n u_m^2}{\int_0^R h^{n-1}u_m^2\,dr}\Bigr)\\
&\quad= -(2n-1)+4(m+n-2)-2(2m+n-4)+1= 2,
\end{align*}
we have $G(\pi^-)=+\infty$. Note that $G(0)=0$ and $G'$ has the same sign as $H$. Then there exists a unique $R_1(n,m)\in(0,\pi)$ such that $G<0$ on $(0,R_1(n,m))$ and $G>0$ on $(R_1(n,m),\pi)$. Therefore, $\eta_{(m)}\sin(R/2)$ is strictly decreasing on $(0,R_1(n,m))$ and strictly increasing on $(R_1(n,m),\pi)$.

(3) Set $f=h^{n-1}u_m^2$ and consider $F=\eta_{(m)}R=\frac{fR}{\int_0^Rf\,dr}$. Direct computation gives
\[
F'=\frac{f'\int_0^Rf\,dr-f^2}{(\int_0^Rf\,dr)^2}\cdot R+\frac{f}{\int_0^Rf\,dr}.
\]
By Lemma~\ref{lemf} we have $f'>0$. Then we define $G=\int_0^Rf\,dr-\frac{f^2}{f'}$. By direct computation we have
\[
G'=\frac{f}{(f')^2}\left(ff''-(f')^2\right),\qquad (\log f)''=\frac{ff''-(f')^2}{f^2}.
\]
Then $G'$ has the same sign as $(\log f)''$. Moreover, we have
\begin{equation}\label{eq-logf}
(\log f)''=\frac{2\tau_m-2z_m^2-2(n-1)h'z_m-(n-1)}{h^2}.
\end{equation}
Set $H=2\tau_m-2z_m^2-2(n-1)h'z_m-(n-1)$. Then $H(0)=-2m-n+1<0$ and $H(\pi^-)=2m+n-3>0$. In addition, $H=0$ implies
\[
H'\big|_{H=0}=-\frac{h'}{h}\Bigl(4\tau_m+(n-1)(n-3)\Bigr).
\]
By Lemma~\ref{lem2-change} and Remark~\ref{rem-change} (taking $R_*=\pi/2$, $W=\frac{4\tau_m+(n-1)(n-3)}{h}$, and $M=-h'$), there exists a unique $R^\circ\in(\pi/2,\pi)$ such that $H<0$ on $(0,R^\circ)$ and $H>0$ on $(R^\circ,\pi)$. Then $G'<0$ on $(0,R^\circ)$ and $G'>0$ on $(R^\circ,\pi)$. From~\eqref{u-sin} we have $G(0)=0$ and $G(\pi^-)=+\infty$, so there exists a unique $R^\star\in(R^\circ,\pi)$ such that $G(R^\star)=0$, and hence $F'>0$ on $[R^\star,\pi)$. Next define
\[
I=R+\frac{f\int_0^Rf\,dr}{f'\int_0^Rf\,dr-f^2}.
\]
Then $F'$ and $I$ have opposite signs on $(0,R^\star)$. Direct computation gives $I(R)=O(R^3)$ as $R\to 0^+$, so $I(0)=0$. In addition, we have
\[
I'=\frac{\int_0^Rf\,dr}{(f'\int_0^Rf\,dr-f^2)^2}\left(\left(2(f')^2-ff''\right)\int_0^Rf\,dr-f^2f'\right).
\]
From Lemma~\ref{lemf} we obtain
\[
2(f')^2-ff''=(f')^2-\left(ff''-(f')^2\right)>0.
\]
Set $J=\int_0^Rf\,dr-\frac{f^2f'}{2(f')^2-ff''}$. Then $J$ has the same sign as $I'$ on $(0,R^\star)$. From~\eqref{eq-logf} we have
\begin{equation}\label{3.12}
ff''-(f')^2=\frac{f^2H}{h^2}.
\end{equation}
Setting $L=(n-1)h'+2z_m$, we note $\frac{f'}{f}=(\log f)'=\frac{L}{h}$, so
\begin{equation}\label{eq-hf'}
hf'=Lf.
\end{equation}
Differentiating~\eqref{eq-hf'} gives
\begin{equation}\label{eq-h^2f''}
h^2f''=L'fh+(L-h')Lf.
\end{equation}
Using~\eqref{3.12},~\eqref{eq-hf'}, and~\eqref{eq-h^2f''}, we obtain $J=\int_0^Rf\,dr-\frac{h^2f'}{L^2-H}$ (with $J(0)=0$) and
\begin{align*}
J'&=f-\frac{(2hh'f'+h^2f'')(L^2-H)-h^2f'(2LL'-H')}{(L^2-H)^2}\\
&=\frac{-f}{(L^2-H)^2}\left((L^2-H)(Lh'+H)-(L^2+H)hL'+LhH'\right)\\
&=\frac{-f}{(L^2-H)^2}(a_2z_m^2+a_1z_m+a_0),
\end{align*}
where
\begin{align*}
a_2&=2\Big((n-1)^2(h')^2+4\tau_m-2(n-1)\Big),\\
a_1&=2h'\Big((n-1)^3(h')^2+4(n-2)\tau_m-(n-1)(3n-5)\Big),\\
a_0&=-2(n-1)\big((n+1)\tau_m-(n-1)\big)(h')^2-2\big(2\tau_m-(n-1)\big)^2.
\end{align*}
Set $P=a_2z_m^2+a_1z_m+a_0$. Thus, on $(0,R^\star)$, $J'$ has the opposite sign to $P$, $I'$ has the same sign as $J$, and $F'$ has the opposite sign to $I$. Using~\eqref{h-asy} and~\eqref{eq-z-asy}, we obtain
\[
P=\frac{2(2m+n-1)c_2}{2m+n}R^2+\frac{2c_4}{3(2m+n)^2(2m+n+2)}R^4+o(R^4)
\]
as $R\to 0^+$, where $c_2=2m^2+2mn-4m-n^2+n$ and
\[
\begin{aligned}
c_4&=-16m^5-(40n-36)m^4+(8n^2-24n+24)m^3 \\
&\quad +(52n^3-132n^2+120n-28)m^2\\
&\quad +(22n^4-60n^3+66n^2-28n)m +\bigl(n^5-3n^3+2n^2\bigr).
\end{aligned}
\]

(3.1) For $2m>\sqrt{3n^2-6n+4}-n+2$, we have $c_2>0$. Set $\phi(h,m)=(n-1)^2h^2-(n^2-4n+3+4\tau_m)$. Clearly $\phi(h,m)<\phi(1,1)=-2(n-1)<0$. From~\eqref{deg2} we get
\begin{align*}
P'\big|_{P=0}&=-2h\bigl(2z_m+(n-1)h'\bigr)\bigl(n^2-4n+3+4\tau_m\bigr)\\
&\quad\times\frac{(n-1)^2h^2-n(n-1)+2\tau_m}{(n-1)^2h^2-\bigl(n^2-4n+3+4\tau_m\bigr)}>0.
\end{align*}
By Lemma~\ref{lem2}, $P>0$ on $(0,R^\star)$, leading to $F'>0$ on $(0,R^\star)$. It follows that $\eta_{(m)}R$ is strictly increasing on $(0,\pi)$.

(3.2) For $2m=\sqrt{3n^2-6n+4}-n+2$, notice
\begin{align*}
c_4\big|_{c_2=0}&=9(n-1)^2\Bigl(2m(n^2-2n+4)+n(n+2)(n-1)\Bigr)>0,\\
P'\big|_{P=0}&=\frac{6(n-1)^2\bigl(2z_m+(n-1)h'\bigr)h^3}{3-h^2}>0.
\end{align*}
The rest of the proof follows as in case~(3.1).

(3.3) For $2m<\sqrt{3n^2-6n+4}-n+2$, set $M=(n-1)^2h^2-n(n-1)+2\tau_m$. Notice $M(0)=M(\pi)=2\tau_m-n(n-1)<0$ and $M(\pi/2)=2\tau_m-n+1>0$, with $M'=2(n-1)^2hh'$. Thus there exist $R_{2,1}\in(0,\pi/2)$ and $R_{2,2}\in(\pi/2,\pi)$ with $M'(R_{2,1})>0$ and $M'(R_{2,2})<0$ such that $P'\big|_{P=0}<0$ on $(0,R_{2,1})\cup(R_{2,2},\pi)$ and $P'\big|_{P=0}>0$ on $(R_{2,1},R_{2,2})$. Applying Lemma~\ref{lem2-change} and Remark~\ref{rem-change} to $P$ on $(0,R_{2,2})$ with $R_*=R_{2,1}$, we obtain that either $P<0$ on $(0,R_{2,2})$, or there exists a unique $R_{2,1}'\in(R_{2,1},R_{2,2})$ such that $P<0$ on $(0,R_{2,1}')$ and $P>0$ on $(R_{2,1}',R_{2,2})$. Moreover, by Remark~\ref{rem-change}, $P(R_{2,2})=0$ implies $P'(R_{2,2})=0$ and $P''(R_{2,2})<0$. Since $P'\big|_{P=0}<0$ on $(R_{2,2},\pi)$, we obtain that $P$ can only cross zero from positive to negative on $(R_{2,2},\pi)$. Therefore, there are three possibilities: (i) $P\leq 0$ on $(0,\pi)$ and $P<0$ on $(0,\pi)\setminus\{R_{2,2}\}$; (ii) $P<0$ on $(0,R_{2,1}')$ and $P>0$ on $(R_{2,1}',\pi)$; (iii) for some $R_{2,2}'\in(R_{2,2},\pi)$, $P<0$ on $(0,R_{2,1}')\cup(R_{2,2}',\pi)$ and $P>0$ on $(R_{2,1}',R_{2,2}')$. Note that $J(0)=0$, $J'$ and $P$ have opposite signs on $(0,R^\star)$, and
\[
J(R^\star)=-\frac{f^2\bigl(ff''-(f')^2\bigr)}{f'\bigl(2(f')^2-ff''\bigr)}<0,
\]
where the inequality follows from $0<R^\circ<R^\star$, which implies $ff''-(f')^2>0$ at $R=R^\star$, together with $f'>0$ and $2(f')^2-ff''>0$. It follows that case~(ii) or case~(iii) occurs. In either case, there exists a unique $R_{2,0}'\in(0,R^\star)$ such that $J>0$ on $(0,R_{2,0}')$ and $J<0$ on $(R_{2,0}',R^\star)$. Since $I(0)=0$, $I'$ has the same sign as $J$ on $(0,R^\star)$, and $\lim_{R\uparrow R^\star} I(R)=-\infty$, there exists a unique $R_2(n,m)\in(0,R^\star)$ such that $I>0$ on $(0,R_2(n,m))$ and $I<0$ on $(R_2(n,m),R^\star)$. Since $F'$ has the opposite sign to $I$ on $(0,R^\star)$ and $F'>0$ on $[R^\star,\pi)$, we obtain $F'<0$ on $(0,R_2(n,m))$ and $F'>0$ on $(R_2(n,m),\pi)$. Thus we complete the proof of~(3).

(4) Consider $F=\eta_{(m)}\tan(R/2)=\frac{h^nu_m^2}{(h'+1)\int_0^Rh^{n-1}u_m^2\,dr}$. Direct computation gives
\begin{align*}
F'&=\frac{h^{n-1}u_m^2}{(h'+1)\left(\int_0^R h^{n-1}u_m^2\,dr\right)^2}\\
&\quad\times\left[\bigl((n-1)h'+2z_m+1\bigr)\int_0^R h^{n-1}u_m^2\,dr-h^nu_m^2\right].
\end{align*}
By Lemma~\ref{nh'+2z_m}, we have $(n-1)h'+2z_m+1\geq nh'+2z_m>0$. Set
\[
H=\int_0^Rh^{n-1}u_m^2\,dr-\frac{h^nu_m^2}{(n-1)h'+2z_m+1}.
\]
Then $H$ has the same sign as $F'$ on $(0,\pi)$. Moreover, $H'=\frac{h^{n-1}u_m^2}{\left((n-1)h'+2z_m+1\right)^2}I$, where
\[
I=-2z_m^2+2\left((1-n)h'+1\right)z_m+(n-2)(h'-1)+2\tau_m.
\]
Using~\eqref{h-asy} and~\eqref{eq-z-asy}, we have
\[
I=\frac{c_2}{2(2m+n)}R^2+\frac{c_4}{24(2m+n)^2(2m+n+2)}R^4+o(R^4),\quad \text{as } R\to 0^+,
\]
where $c_2=4m^2-n^2+4mn-4m+2n$ and
\[
\begin{aligned}
c_4&=-16m^4-32nm^3+(32n^2-112n+16)m^2\\
&\quad+(48n^3-152n^2+96n)m+n^4-4n^2.
\end{aligned}
\]

(4.1) For $2m>\sqrt{2n^2-4n+1}-n+1$, we have $c_2>0$. Choosing $a_2=-2$, $a_1=2\left((1-n)h'+1\right)$, and $a_0=(n-2)(h'-1)+2\tau_m$ in~\eqref{deg2}, we get
\begin{align*}
I'\big|_{I=0}
&=\frac{1-h'}{h}\Bigl(-(n-2)^2h'+4\tau_m-2n+4+4z_m\Bigr)\\
&\ge \frac{1-h'}{h}\Bigl(-(n-2)^2+4\tau_m-2n+4+4m\Bigr)\\
&=\frac{1-h'}{h}\bigl(4m^2-n^2+4mn-4m+2n\bigr)>0,
\end{align*}
where the first inequality uses $z_m\geq m$ (see~\cite[Thm.~15]{LXZ25}). By Lemma~\ref{lem2}, $I>0$ on $(0,\pi)$, and hence $F'>0$.

(4.2) For $2m=\sqrt{2n^2-4n+1}-n+1$, we have $c_4\big|_{c_2=0}=12n^2(n-2)^2>0$. Since $h'<1$ and $z_m>m$ on $(0,\pi)$ (see~\cite[Thm.~15]{LXZ25}), the first inequality in~(4.1) is strict, so $I'\big|_{I=0}>0$ still holds when $c_2=0$. Applying Lemma~\ref{lem2} to $I$, we obtain $I>0$, leading to $F'>0$ on $(0,\pi)$.

(4.3) For $2m<\sqrt{2n^2-4n+1}-n+1$, $I=0$ implies
\[
z_m=\frac{\sqrt{(n-1)^2(h')^2-2h'+4\tau_m-2n+5}-(n-1)h'+1}{2}.
\]
Set
\[
J=-(n^2-2n+2)h'+4\tau_m-2n+6+2\sqrt{(n-1)^2(h')^2-2h'+4\tau_m-2n+5}.
\]
Then $J(0)=4m^2-n^2+4mn-4m+2n<0$ and $J(\pi/2)>0$. It is straightforward to verify that $J$ is strictly increasing on $(0,\pi/2]$ (with $J'>0$ on $(0,\pi/2)$), and $J>0$ on $(\pi/2,\pi)$. Thus there exists a unique $R_3\in(0,\pi/2)$ such that $J<0$ on $(0,R_3)$, $J'(R_3)>0$, and $J>0$ on $(R_3,\pi)$. Since $c_2<0$, $I(\pi^-)=4m+2n-4>0$, and $I'\big|_{I=0}=\frac{1-h'}{h}J$, Lemma~\ref{lem2-change} and Remark~\ref{rem-change} yield $R_4\in(R_3,\pi)$ such that $I<0$ on $(0,R_4)$ and $I>0$ on $(R_4,\pi)$. Notice
\begin{align*}
&\lim_{R\to\pi^-}\Bigl((n-1)h' + 2z_m + 1-\frac{h^n u_m^2}{\int_0^R h^{n-1}u_m^2\,dr}\Bigr)\\
&\quad= -(n-1)+2(m+n-2)+1-(2m+n-4)= 2.
\end{align*}
Then we have $H(\pi^-)=+\infty$. Since $H(0)=0$ and $H'$ has the same sign as $I$, there exists a unique $R_3(n,m)\in(0,\pi)$ such that $H<0$ on $(0,R_3(n,m))$ and $H>0$ on $(R_3(n,m),\pi)$. Finally, since $F'$ has the same sign as $H$, we complete the proof of~(4).

(5) On $(0,\pi/2)$, consider $F=\log\bigl(\eta_{(m)}\tan R\bigr)=n\log h-\log h'+2\log u_m-\log\bigl(\int_0^Rh^{n-1}u_m^2\,dr\bigr)$. Direct computation gives
\begin{align*}
F'&=\frac{1}{hh'\int_0^R h^{n-1}u_m^2\,dr}\\
&\quad\times\left[\bigl((n-1)(h')^2+2h'z_m+1\bigr)\int_0^R h^{n-1}u_m^2\,dr-h^nh'u_m^2\right].
\end{align*}
Set
\[
G=\int_0^Rh^{n-1}u_m^2\,dr-\frac{h^nh'u_m^2}{(n-1)(h')^2+2h'z_m+1}.
\]
Then $G(0)=0$ and $G'=\frac{2h^{n-1}u_m^2}{\left((n-1)(h')^2+2h'z_m+1\right)^2}H$, where
\[
H=-(h')^2z_m^2+\left(1-(n-1)(h')^2\right)h'z_m+(\tau_m-1)(h')^2+1.
\]
Using~\eqref{h-asy} and~\eqref{eq-z-asy}, we have $H=\frac{2m^2+2mn+n}{2m+n}R^2+o(R^2)$ as $R\to 0^+$. Choosing $a_2=-(h')^2$, $a_1=\left(1-(n-1)(h')^2\right)h'$, and $a_0=(\tau_m-1)(h')^2+1$ in~\eqref{deg2}, we have
\[
H'\big|_{H=0}=\frac{h}{h'}\Bigl((2\tau_m+n-3)(h')^2+3+4h'z_m\Bigr)>0.
\]
By Lemma~\ref{lem2} we have $H>0$. Then $G>0$, leading to $F'>0$. Thus we complete the proof of~(5).
\end{proof}

Next we give the proof of Theorem~\ref{thm3}.

\begin{proof}[Proof of Theorem~\ref{thm3}]
Consider $F=\eta_{(0)}\tan(R/2)=\frac{h^n}{(h'+1)\int_0^R h^{n-1}\,dr}$. Direct computation gives
\begin{align*}
F'&=\frac{h^{n-1}}{(h'+1)^2\left(\int_0^R h^{n-1}\,dr\right)^2}\\
&\quad\times\left[\bigl(n(h')^2+nh'+h^2\bigr)\int_0^R h^{n-1}\,dr-h^n(h'+1)\right].
\end{align*}
Set $G=n(h')^2+nh'+h^2$. Then $G$ has two zeros at $R_1=\pi$ and $R_2=\pi-\arccos(\frac{1}{n-1})$. Since $G\geq 0$ on $(0,R_2)$ and $G\leq 0$ on $(R_2,\pi)$, we have $F'<0$ on $[R_2,\pi)$. On $(0,R_2)$, set
\[
H=\int_0^R h^{n-1}\,dr-\frac{h^n(h'+1)}{n(h')^2+nh'+h^2},
\]
which has the same sign as $F'$ on $(0,R_2)$. Notice $H(0)=0$ and
\[
H'=\frac{-(n-2)(h'+1)h^{n+1}}{\left(n(h')^2+nh'+h^2\right)^2}<0.
\]
Then $H<0$ and $F'<0$ on $(0,R_2)$. Therefore, $\eta_{(0)}\tan(R/2)$ is strictly decreasing on $(0,\pi)$. Finally, since $\frac{\sin R}{\tan(R/2)}$, $\frac{\sin(R/2)}{\tan(R/2)}$, and $\frac{R}{\tan(R/2)}$ are strictly decreasing on $(0,\pi)$, we complete the proof.
\end{proof}

\section{Proofs of the results for \texorpdfstring{$\eta_{(m)}$}{eta\_(m)} in \texorpdfstring{$n$}{n}-dimensional hyperbolic space}
Throughout this section, we work in hyperbolic space $\H^n$, so $K=-1$, $h(r)=\sinh r$, $h'(r)=\cosh r$, and $(h')^2-h^2=1$. We first prove the following lemma.
\begin{lem}\label{lem3}
For $n\geq 3$, we have $h'z_m>m$ on $(0,+\infty)$.
\end{lem}
\begin{proof}[Proof of Lemma~\ref{lem3}]
Consider $F=h'z_m-m$. Using~\eqref{h-asy} and~\eqref{eq-z-asy}, we get $F=\frac{m^2+m}{2m+n}R^2+o(R^2)$ as $R\to 0^+$. Moreover, $F=0$ implies
\begin{align*}
F'\big|_{F=0}&=\frac{1}{h}\left(h^2z_m+\tau_mh'-(n-2)(h')^2z_m-h'z_m^2\right)\\
&=\frac{1}{h}\left(h^2z_m+\tau_mh'-m(n-2)h'-\frac{m^2}{h'}\right)\\
&>\frac{1}{h}\left(\tau_m-m(n-2)-m^2\right)=0.
\end{align*}
Applying Lemma~\ref{lem2} to $F$, we complete the proof.
\end{proof}

\begin{rem}
As in Remark~\ref{rem16}, combining Lemma~\ref{lem3} with~\cite[Thm.~15]{LXZ25} yields the following two-sided estimate for $\sigma_{(m)}$ in hyperbolic space:
\[
\frac{2m}{\sinh(2R)}<\sigma_{(m)}<\frac{m}{\sinh R},\quad R\in(0,+\infty).
\]
\end{rem}

Now we give the proofs of Theorem~\ref{thm6} and Theorem~\ref{thm7}.
\begin{proof}[Proof of Theorem~\ref{thm6}]
Part~(1) was proved in~\cite[Thm.~17]{LXZ25}. It remains to prove parts~(2)--(5).

(2) Consider $F=\log\bigl(\eta_{(m)}\sinh(R/2)\bigr)=(n-1)\log h+2\log u_m+\log\bigl(\sinh(R/2)\bigr)-\log\bigl(\int_0^R h^{n-1}u_m^2\,dr\bigr)$. Since $\coth(R/2)=\frac{h'+1}{h}$, we have
\begin{align*}
F'&=\frac{(n-1)h'}{h}+\frac{2u_m'}{u_m}+\frac{1}{2}\coth\frac{R}{2}-\frac{h^{n-1}u_m^2}{\int_0^R h^{n-1}u_m^2\,dr}\\
&=\frac{(2n-1)h'+4z_m+1}{2h\int_0^R h^{n-1}u_m^2\,dr}\left(\int_0^Rh^{n-1}u_m^2\,dr-\frac{2h^nu_m^2}{(2n-1)h'+4z_m+1}\right).
\end{align*}
Set
\[
G=\int_0^Rh^{n-1}u_m^2\,dr-\frac{2h^nu_m^2}{(2n-1)h'+4z_m+1}.
\]
Then $G(0)=0$. As $R\to +\infty$,~\eqref{u-sinh} gives
\begin{align*}
\int_0^Rh^{n-1}u_m^2\,dr&=\frac{C_{m,n}^2e^{(n-1)R}}{2^{n-1}(n-1)}+o(e^{(n-1)R}),\\
\frac{2h^nu_m^2}{(2n-1)h'+4z_m+1}&=\frac{C_{m,n}^2e^{(n-1)R}}{2^{n-2}(2n-1)}+o(e^{(n-1)R}),
\end{align*}
so $G(R)=\frac{C_{m,n}^2e^{(n-1)R}}{2^{n-1}(n-1)(2n-1)}+o(e^{(n-1)R})$ and $\lim_{R\to+\infty}G(R)=+\infty$. Moreover, $G'=\frac{h^{n-1}u_m^2}{\left((2n-1)h'+4z_m+1\right)^2}H$, where
\[
H=-8z_m^2+\left((12-8n)h'+4\right)z_m+(2n-1)h^2+2(n-1)(h'-1)+8\tau_m.
\]
Using~\eqref{h-asy} and~\eqref{eq-z-asy}, we obtain
\[
H=\frac{3n^2-4m^2-4mn+12m-2n}{2m+n}R^2+o(R^2),\quad \text{as } R\to 0^+.
\]

(2.1) For $2m<\sqrt{4n^2-8n+9}-n+3$, we have $3n^2-4m^2-4mn+12m-2n>0$. Choosing $a_2=-8$, $a_1=(12-8n)h'+4$, and $a_0=(2n-1)h^2+2(n-1)(h'-1)+8\tau_m$ in~\eqref{deg2}, we get
\begin{align*}
H'\big|_{H=0}
&=\frac{h'-1}{2h}\Bigl((2n-1)^2(h')^2+(8n^2-12n+6)h'\\
&\qquad{}+8n-7-16\tau_m+8(h'+1)z_m\Bigr)\\
&=\frac{h'-1}{2h}\Bigl((4n^2-8n+7)(h')^2+(8n^2-16n+14)h'\\
&\qquad{}+8n-5-16\tau_m\\
&\qquad{}+2(h'+1)\sqrt{(4n^2-8n+7)(h')^2+2h'+16\tau_m-8n+7}\Bigr)\\
&\geq\frac{2(h'-1)}{h}\Bigl(3n^2-4n+4-4\tau_m+\sqrt{4n^2-16n+16+16\tau_m}\Bigr)\\
&=\frac{2(h'-1)}{h}\bigl(3n^2-4m^2-4mn+12m-2n\bigr)>0.
\end{align*}
By Lemma~\ref{lem2} we have $H>0$. Then $G>0$, leading to $F'>0$. Thus $\eta_{(m)}\sinh(R/2)$ is strictly increasing on $(0,+\infty)$.

(2.2) For $2m>\sqrt{4n^2-8n+9}-n+3$, set
\begin{align*}
I&=(4n^2-8n+7)(h')^2+(8n^2-16n+14)h'+8n-5-16\tau_m \\
&\quad +2(h'+1)\sqrt{(4n^2-8n+7)(h')^2+2h'+16\tau_m-8n+7}.
\end{align*}
Then $I$ is strictly increasing on $(0,+\infty)$ (with $I'>0$), $I(0)=4(3n^2-4m^2-4mn+12m-2n)<0$, and $I(+\infty)=+\infty$. Thus there exists a unique $R_4^\star>0$ such that $I<0$ on $(0,R_4^\star)$, $I'(R_4^\star)>0$, and $I>0$ on $(R_4^\star,+\infty)$. Since $H(+\infty)=+\infty$ and $H'\big|_{H=0}=\frac{h'-1}{2h}I$, Lemma~\ref{lem2-change} and Remark~\ref{rem-change} yield $R_5^\star>R_4^\star$ such that $H<0$ on $(0,R_5^\star)$ and $H>0$ on $(R_5^\star,+\infty)$. Since $G(0)=0$, $G(+\infty)=+\infty$, and $G'$ has the same sign as $H$, there exists a unique $R_4(n,m)>0$ such that $G<0$ on $(0,R_4(n,m))$ and $G>0$ on $(R_4(n,m),+\infty)$. Finally, since $F'$ has the same sign as $G$, we complete the proof of~(2).

(3) It is straightforward to verify that the definitions and differentiation identities for $f$, $F$, $G$, $H$, $I$, $J$ in the proof of Theorem~\ref{thm2}(3) remain valid here. Notice $H(0)=-2m-n+1<0$. In addition, $H=0$ implies
\[
H'\big|_{H=0}=-\frac{h'}{h}\Bigl(4\tau_m+(n-1)(n-3)\Bigr)<0.
\]
Applying Lemma~\ref{lem2} to $-H$, we have $H<0$ on $(0,+\infty)$. Note that $f'=h^{n-2}u_m^2\bigl((n-1)h'+2z_m\bigr)>0$ on $(0,+\infty)$. Then $G$ is well-defined. Since $G'$ has the same sign as $H$ and $G(0)=0$, we have $G<0$ on $(0,+\infty)$. Hence $(\log f)''<0$ and $2(f')^2-ff''>(f')^2>0$ on $(0,+\infty)$. Therefore, $I$ and $J$ are well-defined on $(0,+\infty)$. Since~\eqref{3.12},~\eqref{eq-hf'}, and~\eqref{eq-h^2f''} still hold, we have
\begin{align*}
J'&=\frac{-f}{(L^2-H)^2}\left((L^2-H)(Lh'+H)-(L^2+H)hL'+LhH'\right)\\
&=\frac{-f}{(L^2-H)^2}P,
\end{align*}
where $P=a_2z_m^2+a_1z_m+a_0$ with
\begin{align*}
a_2&=2\left((n-1)^2h^2+4\tau_m+n^2-4n+3\right),\\
a_1&=2h'\left((n-1)^3h^2+4(n-2)\tau_m+(n-1)(n-2)(n-3)\right),\\
a_0&=-2\left((n^2-1)\tau_m-(n-1)^2\right)h^2-2\tau_m(4\tau_m+n^2-4n+3).
\end{align*}
Thus $P$ and $J'$ have opposite signs on $(0,+\infty)$. Using~\eqref{h-asy} and~\eqref{eq-z-asy}, we obtain
\[
P=\frac{2(2m+n-1)c_2}{2m+n}R^2+\frac{2c_4}{3(2m+n)^2(2m+n+2)}R^4+o(R^4)
\]
as $R\to 0^+$, where $c_2=n^2-n-2m^2-2mn+4m$ and $c_4$ is the same polynomial as in the proof of Theorem~\ref{thm2}(3).

(3.1) For $2m<\sqrt{3n^2-6n+4}-n+2$, we have $c_2>0$. In addition, $P=0$ implies
\begin{align*}
P'\big|_{P=0}&=2h\bigl(n^2-4n+3+4\tau_m\bigr)\bigl(2z_m+(n-1)h'\bigr)\\
&\quad\times\frac{(n-1)^2h^2+n^2-n-2\tau_m}{(n-1)^2h^2+\bigl(n^2-4n+3+4\tau_m\bigr)}>0.
\end{align*}
By Lemma~\ref{lem2} we have $P>0$, leading to $F'>0$. Thus $\eta_{(m)}R$ is strictly increasing on $(0,+\infty)$.

(3.2) For $2m=\sqrt{3n^2-6n+4}-n+2$, notice $c_4\big|_{c_2=0}=9(n-1)^2\bigl(2mn^2-4mn+8m+n^3+n^2-2n\bigr)>0$. Since $n^2-n-2\tau_m=c_2=0$, the numerator $(n-1)^2h^2+n^2-n-2\tau_m$ in~(3.1) reduces to $(n-1)^2h^2>0$. Therefore, we still have $P'\big|_{P=0}>0$ on $(0,+\infty)$, and Lemma~\ref{lem2} again gives $P>0$ and $F'>0$.

(3.3) For $2m>\sqrt{3n^2-6n+4}-n+2$, set $M=(n-1)^2h^2+n^2-n-2\tau_m$. Notice $M(0)=c_2<0$. Then there exists a unique $R_5>0$ such that $M<0$ on $(0,R_5)$, $M'(R_5)>0$, and $M>0$ on $(R_5,+\infty)$. Since $P(0)=0$ and $P(+\infty)=+\infty$ by~\eqref{u-sinh}, Lemma~\ref{lem2-change} and Remark~\ref{rem-change} yield $\bar{R}_5>R_5$ such that $P<0$ on $(0,\bar{R}_5)$ and $P>0$ on $(\bar{R}_5,+\infty)$. Since $J'$ has the opposite sign to $P$, $J$ first strictly increases and then strictly decreases on $(0,+\infty)$. Direct computation gives $J=O(R^{2m+n+2})$ as $R\to 0^+$. Then $J(0)=0$. Thus either (i) $I$ strictly increases on $(0,+\infty)$, or (ii) $I$ first strictly increases and then strictly decreases. From~\eqref{u-sinh}, we have
\begin{equation}\label{f-asy}
f=
\begin{cases}
\frac{1}{4}C_{m,3}^2\left(e^{2R}-4\tau_mR+O(1)\right), & n=3,\\[2pt]
\left(\frac{1}{2}\right)^{n-1}C_{m,n}^2e^{(n-1)R}\left(1-\alpha e^{-2R}+o(e^{-2R})\right), & n\ge4,
\end{cases}
\end{equation}
where $\alpha=n-1+\frac{4\tau_m}{n-3}$, and hence, as $R\to+\infty$,
\[
I=
\begin{cases}
R-\dfrac{e^{2R}}{8\tau_mR^2}+o\!\left(\dfrac{e^{2R}}{R^2}\right), & n= 3,\\[6pt]
R-\dfrac{(n-3)^2}{4\left((n-1)(n-3)+4\tau_m\right)}e^{2R}+o(e^{2R}), & n\geq4.
\end{cases}
\]
Thus $I(+\infty)=-\infty$, so case~(ii) occurs. It follows that there exists $R_5(n,m)>0$ such that $I>0$ on $(0,R_5(n,m))$ and $I<0$ on $(R_5(n,m),+\infty)$. Since $F'$ has the opposite sign to $I$, we complete the proof of~(3.3).

(4) Consider $F=\eta_{(m)}\tanh(R/2)=\frac{h^nu_m^2}{(h'+1)\int_0^Rh^{n-1}u_m^2\,dr}$. The formulas for $F'$, $H$, $H'$, and $I$ in the proof of Theorem~\ref{thm2}(4) remain valid here. Since $h'>0$ and $z_m>0$, we have $(n-1)h'+2z_m+1>0$. Using~\eqref{h-asy} and~\eqref{eq-z-asy}, we obtain
\[
I=\frac{c_2}{2(2m+n)}R^2+\frac{c_4}{24(2m+n)^2(2m+n+2)}R^4+o(R^4),\quad \text{as } R\to 0^+,
\]
where $c_2=n^2-4mn-4m^2+4m-2n$ and $c_4$ is the same polynomial as in the proof of Theorem~\ref{thm2}(4).

(4.1) For $2m<\sqrt{2n^2-4n+1}-n+1$, we have $c_2>0$. In addition, $I=0$ implies
\begin{align*}
I'\big|_{I=0}&=\frac{h'-1}{h}\left((n-2)^2h'-4\tau_m+2n-4-4z_m\right)\\
&\geq\frac{h'-1}{h}\left((n-2)^2-4\tau_m+2n-4-4m\right)>0,
\end{align*}
where the first inequality uses $z_m\leq m$ (see~\cite[Thm.~15]{LXZ25}). Then $I>0$ on $(0,+\infty)$, leading to $F'>0$, so $\eta_{(m)}\tanh(R/2)$ is strictly increasing on $(0,+\infty)$.

(4.2) For $2m=\sqrt{2n^2-4n+1}-n+1$, notice $c_4\big|_{c_2=0}=12n^2(n-2)^2>0$. Since $h'>1$ and $z_m<m$ on $(0,+\infty)$ (see~\cite[Thm.~15]{LXZ25}), the first inequality in~(4.1) is strict, so $I'\big|_{I=0}>0$ still holds when $c_2=0$, and Lemma~\ref{lem2} again yields $I>0$ and $F'>0$ on $(0,+\infty)$.

(4.3) For $2m>\sqrt{2n^2-4n+1}-n+1$, set $J=(n-2)^2h'-4\tau_m+2n-4-4z_m$. Since $z_m$ is strictly decreasing on $(0,+\infty)$ (see~\cite[Thm.~15]{LXZ25}), $J$ is strictly increasing on $(0,+\infty)$ (with $J'>0$). Note that $J(0)=c_2<0$ and $J(+\infty)=+\infty$. Thus there exists a unique $R_6>0$ such that $J<0$ on $(0,R_6)$, $J'(R_6)>0$, and $J>0$ on $(R_6,+\infty)$. Since $I(0)=0$, $I(+\infty)=+\infty$, and $I'\big|_{I=0}=\frac{h'-1}{h}J$, Lemma~\ref{lem2-change} and Remark~\ref{rem-change} yield $R_6'>R_6$ such that $I<0$ on $(0,R_6')$ and $I>0$ on $(R_6',+\infty)$. Hence $H$ first strictly decreases and then strictly increases on $(0,+\infty)$. Moreover,~\eqref{f-asy} gives
\[
H=\frac{C_{m,n}^2}{2^{n-2}(n-1)^2}e^{(n-2)R}\left(1+o(1)\right),\quad \text{as } R\to+\infty,
\]
so $H(+\infty)=+\infty$. Since $H(0)=0$, there exists a unique $R_6(n,m)>0$ such that $H<0$ on $(0,R_6(n,m))$ and $H>0$ on $(R_6(n,m),+\infty)$. Noting that $F'$ has the same sign as $H$, we complete the proof of~(4).

(5) Consider $F=\log\bigl(\eta_{(m)}\tanh R\bigr)=n\log h+2\log u_m-\log h'-\log\bigl(\int_0^Rh^{n-1}u_m^2\,dr\bigr)$. The expressions for $F'$, $G$, and $H$ in the proof of Theorem~\ref{thm2}(5) remain valid here. Using~\eqref{h-asy} and~\eqref{eq-z-asy}, we have $H=-\frac{2m^2+2mn+n}{2m+n}R^2+o(R^2)$ as $R\to 0^+$. In addition, $H=0$ implies
\[
H'\big|_{H=0}=-\frac{h}{h'}\left((2\tau_m+n-3)(h')^2+3+4h'z_m\right)<0.
\]
Applying Lemma~\ref{lem2} to $-H$, we have $H<0$ on $(0,+\infty)$. Then $G<0$, leading to $F'<0$. Thus we complete the proof of~(5).
\end{proof}

\begin{proof}[Proof of Theorem~\ref{thm7}]
Consider $F=\eta_{(0)}\tanh(R/2)=\frac{h^n}{(h'+1)\int_0^R h^{n-1}\,dr}$. Then
\begin{align*}
F'&=\frac{h^{n-1}}{(h'+1)^2\left(\int_0^R h^{n-1}\,dr\right)^2}\\
&\quad\times\left[\bigl(n(h')^2+nh'-h^2\bigr)\int_0^R h^{n-1}\,dr-h^n(h'+1)\right].
\end{align*}
Since $n(h')^2+nh'-h^2=(n-1)(h')^2+nh'+1>0$, we set
\[
G=\int_0^Rh^{n-1}\,dr-\frac{h^n(h'+1)}{n(h')^2+nh'-h^2}.
\]
Notice $G(0)=0$. In addition, we have
\[
G'=\frac{(n-2)(h'+1)h^{n+1}}{\left(n(h')^2+nh'-h^2\right)^2}>0.
\]
Thus $G>0$ and $F'>0$ on $(0,+\infty)$. Then $\eta_{(0)}\tanh(R/2)$ is strictly increasing on $(0,+\infty)$. Since $\sinh R/\tanh(R/2)$, $\sinh(R/2)/\tanh(R/2)$, and $R/\tanh(R/2)$ are strictly increasing on $(0,+\infty)$, we complete the proof.
\end{proof}

\section{Proofs of the results for \texorpdfstring{$\xi_{(m)}$}{xi\_(m)}}
Recall from Section~2 that $h''=-Kh$, where $K=1$ on $\mathbb S^n$ and $K=-1$ on $\mathbb H^n$. Before proving Theorems~\ref{xi-sphere} and~\ref{xi-hyperbolic}, we prove the following lemma.
\begin{lem}\label{lem-xi}
In the spherical case $n=3$, we have $z_m<m+1$ on $(0,\pi)$. In the hyperbolic case $n\ge4$, we have
\[
h'z_m<\frac{\tau_m}{n-3}\quad \text{on }(0,+\infty).
\]
\end{lem}
\begin{proof}[Proof of Lemma~\ref{lem-xi}]
First consider $F=z_m-m-1$ on $\mathbb S^3$. Then $F(0)=-1<0$. In addition, $F=0$ implies
\[
hF'\big|_{F=0}=\tau_m-z_m^2-h'z_m=-(h'+1)(m+1)<0.
\]
Applying Lemma~\ref{lem2} to $-F$, we have $F<0$. Next, on $\mathbb H^n$ ($n\geq4$), set $G=h'z_m-\frac{\tau_m}{n-3}$. Then $G(0)=\frac{-m^2-m}{n-3}<0$. Moreover, $G=0$ implies
\begin{align*}
G'\big|_{G=0}&=\frac{1}{h}\left(h^2z_m+\tau_mh'-(n-2)(h')^2z_m-h'z_m^2\right)\\
&=\frac{-\tau_m(\tau_m+n-3)}{(n-3)^2hh'}<0.
\end{align*}
Applying Lemma~\ref{lem2} to $-G$, we complete the proof.
\end{proof}

\begin{proof}[Proof of Theorems~\ref{xi-sphere} and~\ref{xi-hyperbolic}]
(1) Consider $F=\log(\xi_{(m)}h^3)=(n+2)\log h+2\log u_m'-\log\left(\int_0^Rh^{n-1}u_m^2\,dr\right)$. Then
\begin{equation}\label{F'-xi}
F'=\frac{1}{h}\left(\frac{2\tau_m}{z_m}-(n-4)h'-\frac{h^nu_m^2}{\int_0^Rh^{n-1}u_m^2\,dr}\right).
\end{equation}
Set $G=2\tau_m-(n-4)h'z_m$. In the spherical case $n=3$, Lemma~\ref{lem-xi} and $h'>-1$ give $G>2m(m+1)-(m+1)>0$; for $n\geq 4$, Lemma~\ref{lem4} gives $G\geq2\tau_m-m(n-4)=m(2m+n)>0$. In the hyperbolic case, clearly $G>0$ for $n=3$, while for $n\geq4$, Lemma~\ref{lem-xi} gives $G\geq2\tau_m-\frac{(n-4)\tau_m}{n-3}=\frac{(n-2)\tau_m}{n-3}>0$. Next set
\[
H=\int_0^Rh^{n-1}u_m^2\,dr-\frac{h^nu_m^2}{2\tau_m/z_m-(n-4)h'}.
\]
Then $H$ has the same sign as $F'$. In addition, we have $H(0)=0$ and
\[
H'=\frac{h^nu_m^2}{\left(2\tau_m-(n-4)h'z_m\right)^2}\left(2(\tau_m-(n-4)h'z_m)z_m'+(n-4)Khz_m^2\right).
\]
Set $\varphi=\tau_m-(n-4)h'z_m$. We divide the proof into three cases.

\medskip
\noindent\textbf{Case 1: $n\ge4$.}
In the sphere, Lemma~\ref{lem4} gives $\varphi\geq\tau_m-m(n-4)=m(m+2)>0$. Since $z_m'>0$ (see~\cite[Thm.~15]{LXZ25}), we have $H'>0$ and hence $F'>0$ on $(0,\pi)$. In hyperbolic space, Lemma~\ref{lem-xi} gives $\varphi\geq\tau_m-\frac{(n-4)\tau_m}{n-3}=\frac{\tau_m}{n-3}>0$. Since $z_m'<0$ (see~\cite[Thm.~15]{LXZ25}), we have $H'<0$ and hence $F'<0$ on $(0,+\infty)$.

\medskip
\noindent\textbf{Case 2: $\mathbb{S}^3$.} We first establish the identity
\begin{equation}\label{id3}
h^3h'(u_m')^2+h^2u_mu_m'-\tau_mhh'u_m^2=2\tau_m\int_0^Rh^2u_m^2\,dr.
\end{equation}
Since the divergence form of~\eqref{eq-ode} for $n=3$ is $(h^2u_m')'=\tau_mu_m$, direct computation gives
\begin{align*}
\frac{d}{dr}\left(h^3h'(u_m')^2\right)&=2\tau_mhh'u_mu_m'-h^2(u_m')^2,\\
\frac{d}{dr}\left(h^2u_mu_m'\right)&=\tau_mu_m^2+h^2(u_m')^2,\\
\frac{d}{dr}\left(-\tau_mhh'u_m^2\right)&=-\tau_m(h')^2u_m^2+\tau_mh^2u_m^2-2\tau_mhh'u_mu_m'.
\end{align*}
Summing these three equalities and integrating from $0$ to $R$ yields~\eqref{id3}. Substituting~\eqref{id3} into~\eqref{F'-xi}, we obtain
\begin{equation}\label{F'-3}
F'=\frac{h'}{hz_m(h'z_m^2+z_m-\tau_mh')}\left((2\tau_m+1)z_m^2-2\tau_m^2+h'z_m(z_m^2+\tau_m)\right),
\end{equation}
where $h'z_m^2+z_m-\tau_mh'=\frac{2\tau_m}{hu_m^2}\int_0^Rh^2u_m^2\,dr>0$ on $(0,\pi)$ by~\eqref{id3}. Set $J=(2\tau_m+1)z_m^2-2\tau_m^2+h'z_m(z_m^2+\tau_m)$. Using~\eqref{eq-z-asy}, we have
\[
J=\frac{2m^2(m+1)}{(2m+3)^2(2m+5)}R^4+o(R^4),\quad \text{as } R\to 0^+.
\]
Moreover, $J=0$ implies $h'=\frac{2\tau_m^2-(2\tau_m+1)z_m^2}{z_m(z_m^2+\tau_m)}$. It follows that
\[
J'\big|_{J=0}=\frac{2\tau_mV^2}{hz_m(z_m^2+\tau_m)^2}>0,
\qquad
V=(z_m^2-m^2)\left((m+1)^2-z_m^2\right).
\]
By Lemma~\ref{lem2} we have $J>0$. Therefore, $F'$ has the same sign as $h'$.

\medskip
\noindent\textbf{Case 3: $\mathbb{H}^3$.}
For $n=3$, set $P=2h'z_m^3+\left((h')^2+2\tau_m+1\right)z_m^2-2\tau_m^2$, which has the opposite sign to $H'$. Write $D=z_m^2+h'z_m-\tau_m=-hz_m'$. Then $P=0$ implies $D=\frac{h^2z_m^2}{2(\tau_m+h'z_m)}$ and
\begin{equation}\label{ineq-xi}
2\tau_m^2=z_m^2\left(2h'z_m+(h')^2+1+2\tau_m\right)>2\tau_mz_m^2.
\end{equation}
It follows that
\begin{align*}
P'\big|_{P=0}&=\frac{2z_m}{h}\left(h^2z_m(z_m+h')-D\left(3h'z_m+(h')^2+2\tau_m+1\right)\right)\\
&=\frac{hz_m^2}{\tau_m+h'z_m}\left(h^2z_m+h'(2\tau_m-z_m^2)\right)>0,
\end{align*}
where the last inequality uses~\eqref{ineq-xi}. Note that $P=\frac{m^2}{2m+3}R^2+o(R^2)$ as $R\to 0^+$ by~\eqref{eq-z-asy}. By Lemma~\ref{lem2} we have $P>0$. Then $H'<0$, leading to $F'<0$.

(2) In hyperbolic space, since $\xi_{(m)}\sinh^3R>0$ is strictly decreasing on $(0,+\infty)$ by part~(1), and the positive functions $\frac{\sinh(R/2)}{\sinh R}$, $\frac{R}{\sinh R}$, and $\frac{\tanh(R/2)}{\sinh R}$ are strictly decreasing on $(0,+\infty)$, the remaining parts of Theorem~\ref{xi-hyperbolic} follow immediately.

In the sphere, note that $\frac{R}{\sin(R/2)}$ and $\frac{\tan(R/2)}{\sin(R/2)}$ are positive and strictly increasing on $(0,\pi)$. To prove part~(2) of Theorem~\ref{xi-sphere}, it suffices to show that $\xi_{(m)}\sin^3(R/2)=\frac{\xi_{(m)}\sin^3R}{8\cos^3(R/2)}$ is strictly increasing on $(0,\pi)$. By part~(1) and the strict increase of $\frac{1}{\cos^3(R/2)}$ on $(0,\pi)$, this holds on $(0,\pi)$ for $n\geq 4$ and on $(0,\pi/2]$ for $n=3$. Since $\sin^3(R/2)$ is strictly increasing on $[\pi/2,\pi)$, it remains only to show that, when $n=3$, $\xi_{(m)}$ is strictly increasing on $(\pi/2,\pi)$. From~\eqref{F'-3} we obtain
\[
\frac{\xi_{(m)}'}{\xi_{(m)}}=F'-\frac{3h'}{h}=\frac{2h'}{hz_m(h'z_m^2+z_m-\tau_mh')}L,
\]
where $L=(\tau_m-1)z_m^2+(2\tau_m-z_m^2)h'z_m-\tau_m^2$. From~\eqref{z} and~\cite[Thm.~15]{LXZ25}, we have $h'z_m=\tau_m-z_m^2-hz_m'<\tau_m-z_m^2$, and hence
\[
L<(\tau_m-1)z_m^2+(2\tau_m-z_m^2)(\tau_m-z_m^2)-\tau_m^2
=\left(z_m^2-(m+1)^2\right)(z_m^2-m^2)<0,
\]
where the last inequality is due to $m<z_m<m+1$ on $(0,\pi)$ (by~\cite[Thm.~15]{LXZ25} and Lemma~\ref{lem-xi}). Since $h'<0$ on $(\pi/2,\pi)$, we obtain $\xi_{(m)}'>0$ on $(\pi/2,\pi)$. Thus we complete the proof.
\end{proof}

\end{document}